\documentclass{amsart}
\usepackage{amssymb,latexsym}

\usepackage{xcolor, hyperref}

\usepackage[all,arc,curve,color,frame,pdf,line]{xy}

\newtheorem{thrm}{Theorem}[section]
\newtheorem{lem}[thrm]{Lemma}

\newtheorem{cor}[thrm]{Corollary}
\newtheorem{notation}[thrm]{Notation}

\theoremstyle{definition}
\newtheorem{definition}[thrm]{Definition}

\theoremstyle{remark}

\numberwithin{equation}{section}

\def\Z{{\mathbb Z}}

\def\la{{\langle}}
\def\ra{{\rangle}}

\def\fix{{\rm fix}}

\def\AGL{{\rm AGL}}
\def\Aut{{\rm Aut}}
\def\Stab{{\rm Stab}}

\def\cal{\mathcal}

\def\Sym{\textrm{Sym}}

\def\WStab{{\rm WStab}}
\def\Cay{{\rm Cay}}

\allowdisplaybreaks

\begin{document}
\title[]{Using a new class of group closure on the Cayley Isomorphism problem}

\author{Ted Dobson}
\address{University of Primorska, UP IAM, Muzejski trg 2, SI-6000 Koper, Slovenia and, University of Primorska, UP FAMNIT, Glagolja\v{s}ka 8, SI-6000 Koper, Slovenia}
\email{ted.dobson@upr.si}

\author{Joy Morris}           
\address{Department of Mathematics and Computer Science\\
University of Lethbridge\\
Lethbridge, AB. T1K 3M4}    
\email{joy.morris@uleth.ca}
\thanks{The first author is supported in part by the Slovenian Research and Innovation Agency (ARIS), research program P1-0285 and research projects J1-50000, J1-70035, J1-70047 and J1-70046.  The second author is supported by the Natural Science and Engineering Research Council of Canada (grant RGPIN-2017-04905).}

\begin{abstract}
We use the class of $5/2$-groups to solve the Cayley Isomorphism problem for several important families of groups.  This class of permutation groups, previously introduced by the first author, was inspired by the class of automorphism groups of vertex-transitive graphs, but also includes automorphism groups of other combinatorial objects, such as configurations.

We show that a number of infinite families of groups that have index-2 cyclic subgroups whose order is square-free or twice a square-free number, have the Directed Cayley Isomorphism property, and therefore the Cayley Isomorphism property. In particular, this is true for dicyclic groups of twice square-free order whose order is not a multiple of three, and for one other infinite family of groups whose status was previously unresolved. It is also true for the direct product of any group $G$ in one of these families, with a cyclic group whose order is coprime to the order of $G$. 

Our work also provides a new proof that abelian groups whose order is square-free or twice a square-free number, as well as dihedral groups of square-free order, have the Directed Cayley Isomorphism property.  The proofs for all of these families of groups uses a unified approach.
%
\end{abstract}

\maketitle

\section{Introduction}

Given a group $R$ and a subset $S \subset R$, the Cayley digraph $\Cay(R,S)$ is the digraph whose vertices are identified with the elements of $R$, with an arc from $g \in R$ to $sg$ if and only if $s \in S$. If $S=S^{-1}$ then every arc is part of a digon that we identify into a single edge, so the digraph becomes a graph. For any $g \in R$, right multiplication by $g$ is an automorphism of the Cayley (di)graph, so $\Cay(R,S)$ contains the (right) regular representation of $R$ as a subgroup. In fact, a (di)graph is isomorphic to a Cayley (di)graph on $R$ if and only if $R$ is a regular subgroup of its automorphism group.

Whenever $\alpha \in \Aut(R)$, it induces a graph isomorphism from $\Cay(R,S)$ to $\Cay(R, \alpha(S))$ in the most natural way. This is not the only isomorphism from $\Cay(R,S)$ to $\Cay(R,\alpha(S))$ since it can be composed with any (di)graph automorphism (for example, right-multiplication by some element of $R$). If (up to (di)graph automorphism) this is the only way to find Cayley (di)graphs isomorphic to $\Cay(R,S)$, we say that $\Cay(R,S)$ has the (Directed) Cayley Isomorphism property. More precisely, $\Cay(R,S)$ has the Directed Cayley Isomorphism (abbreviated as DCI) property if whenever $\Cay(R,S) \cong \Cay(R,T)$, there is some $\alpha \in \Aut(R)$ such that $\alpha(S)=T$. Similarly, $\Cay(R,S)$ has the Cayley Isomorphism (abbreviated as CI) property if $S=S^{-1}$ (so that $\Cay(R,S)$ is a graph) and whenever $\Cay(R,S) \cong \Cay(R,T)$, there is some $\alpha \in \Aut(R)$ such that $\alpha(S)=T$.

A group $R$ has the Directed Cayley Isomorphism (DCI) property if every Cayley digraph on $R$ has the DCI property. It has the Cayley Isomorphism (CI) property if whenever $S \subset R$ with $S=S^{-1}$, $\Cay(R,S)$ has the CI property. It should be clear from these definitions that if a group has the DCI property, then it also has the CI property. The converse is not true; many examples are known of groups that have the CI property but not the DCI property, with $\mathbb Z_4 \times \mathbb Z_2$ and $\mathbb Z_8$ being the smallest.

Babai proved \cite{Babai1977} that a (di)graph $\Gamma=\Cay(R,S)$ has the (D)CI property if and only if any two regular subgroups isomorphic to $R$ in $\Aut(\Gamma)$, are conjugate in $\Aut(\Gamma)$. 

Based on Babai's result, one of the most commonly-used and powerful techniques for determining groups that do or do not have the CI or DCI property, is to use so-called $2$-closures of permutation groups. The $2$-closure $G^{(2)}$ of the permutation group $G$ of degree $n$ acting on the set $\Omega$ is the group containing every $\gamma \in \Sym(n)$ with the property that for every $x,y \in \Omega$, there is some $g \in G$ such that $\gamma(x)=g(x)$ and $\gamma(y)=g(y)$. In other words, the $2$-closure of a group is the largest permutation group that has the same orbits on the ordered pairs of elements of the underlying set. The group $G$ is $2$-closed if $G^{(2)}=G$.

Automorphism groups of graphs and of digraphs are always $2$-closed groups, so if we can show that whenever $R_1 \cong R_2$ are acting regularly and $G=\langle R_1,R_2\rangle$, then $R_1$ and $R_2$ are conjugate in $G^{(2)}$, this proves that $R_1$ has the DCI property (which implies the CI property). If we want to prove the CI property in the absence of the DCI property, the hypothesis that $S=S^{-1}$ must be essential to the proof.

There is a natural inductive approach to proving that various families of groups have the (Directed) Cayley Isomorphism property. The next two paragraphs explaining this approach use ideas and notation that will be defined and explained in the next section for readers not already familiar with them, but we hope they provide some intuitive motivation even for readers who may not fully understand the notation.

Suppose that $R_1$ and $R_2$ are isomorphic groups in a family of interest, acting regularly, and both admit some block system $\mathcal B$.  Inductively assume that there is some $g' \in \langle R_1/\mathcal B,R_2/\mathcal B\rangle ^{(2)}$ that conjugates $R_2/\mathcal B$ to $R_1/\mathcal B$. Find a corresponding $g \in \langle R_1, R_2\rangle^{(2)}$, and conclude that after conjugating $R_2$ by $g$, $R_1$ and $R_2$ have the same action on the blocks of $\mathcal B$. Some work would still remain to ensure that the actions of $R_1$ and $g^{-1}R_2 g$ on any given block of $\mathcal B$ are the same (perhaps after additional conjugation), but that problem might be tractable. We have also ignored the challenge of ensuring that both regular groups admit $\mathcal B$ in the first place.

Unfortunately, this approach fails because there is no reason to believe that a ``corresponding $g \in \langle R_1,R_2\rangle^{(2)}$" exists. More precisely, it can happen that 
$$\langle R_1/\mathcal B, R_2/\mathcal B\rangle^{(2)} > \langle R_1,R_2\rangle^{(2)}/\mathcal B.$$ 
In this situation, there is no $g \in \langle R_1, R_2\rangle^{(2)}$ such that $g/\mathcal B = g'$. Perhaps a more intuitive way to say this is that  the $2$-closure of groups does not behave well with respect to quotient groups.

The goal of this paper is to show that despite the above issues, an approach using related ideas does work to show that the families of groups we are studying do have the DCI property. 
We avoid the problem we have identified partly by showing that in the families of groups we study in this paper, we do not need to use the entire $2$-closure to find an element that conjugates $R_2$ to $R_1$. It turns out that we can ensure that the conjugating element we need  lies in the recently-defined $5/2$-closure of $\langle R_1, R_2\rangle$, which is a subgroup of the $2$-closure. Although  under some additional assumptions this smaller closure does behave well with respect to quotients, it turns out that the additional assumptions are not easy to prove in our context, and in fact we do not need to make the quotient argument directly. Instead, the additional detail we find about the conjugating element allows us to prove that the regular groups we begin with are in fact conjugate in the $5/2$-closure of the group they generate. 

One added benefit of using the $5/2$-closure is that the automorphism group of every incidence geometry (a collection of sets in which any two sets intersect in at most point; these have also been referred to as $1$-intersecting set systems in other work by the first author) is $5/2$-closed, and there is at least one additional combinatorial object to which this applies, for which the Cayley isomorphism problem has been considered: namely configurations.  See \cite{Grunbaum2009} or \cite{PisanskiS2013} for precise definitions or more information about configurations, and \cite{KoikeKMM2019}, where circulant balanced configurations of $\Z_n$ are shown to be CI.  

For all of this to really make sense, it is necessary to understand the $5/2$-closure of a group and some of the results about this closure.

\section{$5/2$-closure}

We will be using imprimitivity extensively during this paper. A set $B \subset \Omega$ is a block of the permutation group $G$ acting on $\Omega$, if for every $g \in G$ we either have $g(B) \cap B=\emptyset$, or $g(B)=B$. When $G$ acts transitively on $\Omega$, the set of all images of $B$ partitions $\Omega$ into blocks. We  denote the collection of sets forming this partition as $\mathcal B$. Then $\mathcal B$ is a block system for $G$, or equivalently a system of imprimitivity for $G$. We will use the former term.

Let $G$ be a group acting faithfully on $\Omega$, and $\mathcal B$ a block system for $G$. We use $\fix_G(\mathcal B)$ to denote the kernel of the action of $G$ on the blocks of $\mathcal B$. We say that $\mathcal B$ is a normal block system if the orbits of $\fix_G(\mathcal B)$ are the blocks of $\mathcal B$. 

When $G$ admits a block system $\mathcal B$, it induces a natural permutation action on the elements of $\mathcal B$. We use $G/\mathcal B$ to denote the action of $G$ considered as a permutation group on the blocks of $\mathcal B$, and $g/\mathcal B$ to denote the action of $g \in G$ on the blocks of $\mathcal B$. For our purposes, $\mathcal B$ will almost always be a normal block system, and in this circumstance we really want to consider $g/\mathcal B$ to represent a coset of the kernel of the action of $G$ on the blocks of $\mathcal B$. With this understanding, we have $|G/\mathcal B|=|G|/|\fix_G(\mathcal B)|$, and it makes sense to talk about $G/\mathcal B$ as (possibly) acting regularly. If $\fix_G(\mathcal B)$ is nontrivial, the action of $G$ on the blocks of $\mathcal B$ could not be sharply transitive. This understanding therefore allows us to use results that require regular subgroups, and apply them to the action of $G$ on the blocks of a normal block system.

If $x \in \Omega$ then $\Stab_G(x)$ is the subgroup of $G$ that fixes the point $x$.

The following definitions first appeared in~\cite{Dobson2023apreprint}, where a variety of basic facts about these concepts were proved. 

\begin{definition}
Let $G$ be a transitive permutation group that admits the block system $\mathcal B$, and $B \in \mathcal B$. Then the \textbf{wreath stabilizer} of $\mathcal B$ in $G$, denoted $\WStab_G(B)$, is the largest subgroup of $$\fix_G(B) \bigcap_{x \in B} \Stab_G(x)$$ whose action is either trivial or transitive on each block of $\mathcal B$.
\end{definition}

Among other things,~\cite{Dobson2023apreprint} proves that if we define a relation on the blocks of $\mathcal B$ by $B\equiv B'$ if and only if $\WStab_G(B)=\WStab_G(B')$, this is an equivalence relation and its equivalence classes are blocks of $G$. To make it easier to compare equivalence classes that arise in this way, it makes more sense to partition the elements of the underlying set $\Omega$ rather than the blocks of $\mathcal B$. We need a name for these equivalence classes.

\begin{definition}
Let $G$ be a transitive permutation group that admits the block system $\mathcal B$, and suppose $x \in B_x \in \mathcal B$, $y \in B_y \in \mathcal B$. Then the \textbf{$\mathcal B$-fixer block system} $\mathcal E$ of $G$ is the partition of the underlying set $\Omega$ given by 
$$x, y \in E \in \mathcal E \text{ if and only if }\WStab_{G}(B_x)=\WStab_{G}(B_y).$$
\end{definition}

We may also form fixer systems on actions on blocks: i.e.~considering the action of $G/\mathcal B$ on $\mathcal C/\mathcal B$, where each block of $\mathcal C$ is a union of blocks of $\mathcal B$ and $\mathcal C/\mathcal B$ denotes the partition of the blocks of $\mathcal B$ induced by the blocks of $\mathcal C$. Regardless of the set on which the fixer system is defined, we regard the fixer system as a partition of $\Omega$, not of $\Omega/\mathcal B$, so the $\mathcal C/\mathcal B$-fixer block system $\mathcal E$ of $G/\mathcal B$ is a block system of $G$, while $\mathcal E/\mathcal B$ is a block system of $G/\mathcal B$. As noted above, this makes it easier for us to compare the systems that arise. When $B$ is a block admitted by a group $G$ and $g \in G$ fixes $B$ setwise, we use $g \vert_B$ to denote the permutation that has the same action as $g$ on $B$, and fixes every other point of $\Omega$.

\begin{definition}
Let $G \le \Sym(n)$ be transitive. For $H \le G$ transitive with normal block system $\mathcal B_H$, let $\mathcal E_{H,\mathcal B_H}$ be the $\mathcal B_H$-fixer system of $H$. 

Suppose that for every transitive subgroup $H \le G$, every normal block system $\mathcal B_H$ of $H$, and every $g \in G$ that fixes each block of $\mathcal B_H$ contained in $E \in \mathcal E_{H, \mathcal B_H}$ setwise, we have $g\vert_E \in G$. Then we say that $G$ is \textbf{$\mathbf{5/2}$-closed}.

The smallest $5/2$-closed group containing $G$ is called the $\mathbf{5/2}$\textbf{-closure} of $G$, denoted $G^{(5/2)}$.
\end{definition}

In~\cite{Dobson2023apreprint} it is shown that the $5/2$-closure of a group always exists and is unique. The name ``5/2-closed" is also explained in that paper; we will not repeat that justification here. There are two other basic results about 5/2-closures that we require in this paper. The first is essential for a process to reasonably be termed a closure.

\begin{thrm}[\cite{Dobson2023apreprint}, Lemma 1.18]\label{5/2-closures nested}
Let $H \le G$ be transitive groups. Then $H^{(5/2)} \le G^{(5/2)}$.
\end{thrm}

The next tells us about the block systems admitted by the $5/2$-closure.

\begin{thrm}[\cite{Dobson2023apreprint}, Theorem 2.4]\label{same blocks}
The groups $G$ and $G^{(5/2)}$ admit the same blocks.
\end{thrm}

We conclude this section with a new result that will be needed in some of our proofs.

\begin{lem}\label{p central}
Let $G=\langle \rho_1, \rho_2\rangle$ be a permutation group of degree $n$, where $|\rho_1|=|\rho_2|=n$. Suppose that $G$ is solvable and admits a block system $\mathcal B_p$ with blocks of size $p$. Let $\mathcal E$ be the $\mathcal B_p$-fixer block system in $G$.

Then $\rho_1^{n/p}$ is central in $\langle \fix_{\langle \rho_1 \rangle}(\mathcal E), \fix_{\langle \rho_2\rangle}(\mathcal E)\rangle$.
\end{lem}

\begin{proof}
Since $G$ is solvable, for each $B \in \mathcal B_p$, $(\fix_G(\mathcal B_p))^B$ has a unique subgroup of order $p$ (this is particularly straightforward in this special case of prime degree, but is also an immediate consequence of Lemma~\ref{solvable blocks}). So $(\rho_2^{n/p})^B \in \langle \rho_1^{n/p}\rangle^B$. If $B, B' \in \mathcal B_p$ with $B, B' \subset E$ for some $E \in \mathcal E$ then $\WStab_G(B)=\WStab_G(B')$. This implies that if $(\rho_2^{n/p})^B=(\rho_1^{in/p})^B$, then $(\rho_2^{n/p})^{B'}=(\rho_1^{in/p})^{B'}$. Thus, for each $E \in \mathcal E$, there is some $k_E$ such that $(\rho_2^{n/p})^E=(\rho_1^{k_En/p})^E$ (take $k_E$ to be the $i$ we have just seen).

It is obvious that $\rho_1$ (and therefore $\fix_{\langle \rho_1\rangle}(\mathcal E)$) centralizes $\rho_1^{n/p}$. Suppose $\rho_2^j \in \fix_{\langle \rho_2\rangle}(\mathcal E)$. Pick any point $x$ and choose $E$  such that $x \in E$. Then $\rho_2^j(x) \in E$, so 
$$\rho_2^j\rho_1^{n/p}(x)=\rho_2^j\rho_2^{k_E^{-1}n/p}(x)=\rho_2^{k_E^{-1}n/p}\rho_2^j(x)=\rho_1^{n/p}\rho_2^j(x).$$
Since this is true for every point $x$ (though the $E$s and the corresponding $k_E$s vary), the proof is complete.
\end{proof}

\section{General results about groups and block systems}

This section contains a variety of fairly simple results that are straightforward to prove, but that will be needed in our main proofs, along with the definitions they require. We also establish notation that will be used throughout the paper. To reduce the likelihood of our results being taken out of context and misunderstood, in the statements of our main theorems we make any assumptions embedded within this notation explicit. However, to simplify the statements of many of our lemmas we employ these notational conventions.

\begin{notation}\label{notn1}
We establish notation that will be used throughout the paper:
\begin{itemize}
\item $G$ will always be a transitive permutation group of degree $n$ or $2n$.
\item $\Omega$ is the underlying set on which $G$ acts.
\item $R$ (or $R_1$ and $R_2$) will be semiregular subgroups of order $n$ in $G$. When $R$ is cyclic, $R=\langle \rho\rangle$. Similarly, $R_1=\langle \rho_1\rangle$, $R_2=\langle \rho_2\rangle$ when these are cyclic.
\item $p$ and $q$ will always be distinct primes, and any $p_i$ will also always be prime. 
\item When we have a sequence of primes $p_1, \ldots, p_k$, we use $n_i$ to denote the product of the first $i$ of these primes, where $1 \le i \le k$, and $n_0=1$. Note that $n_1=p_1$ is always prime.
\item $\mathcal B_m$ will be used to denote a normal block system with blocks of size $m$. 
\end{itemize}
\end{notation}

We will  be interested in integers $n$ that have the form either $k$ or $2k$, where $k$ is square-free. (So if $n$ is not square-free, it is only because $4 \mid n$.) We define a term for such integers to avoid writing the full explanation over and over.

\begin{definition}\label{almost square-free}
Let $n \in \{k, 2k\}$ where $k$ is positive and square-free. Then we say that $n$ is \textbf{almost square-free}.
\end{definition}

We frequently study solvable groups that contain regular (or semiregular of order $n$) cyclic subgroups in this paper, so it is important to understand their structure.

\begin{lem}\label{solvable blocks}
Let $n$ be almost square-free, $R\le G$, and $R$ cyclic.  Suppose $G$ is solvable and admits blocks of size $k$ for every $k \mid n$. Then $R$ is the unique regular cyclic subgroup in $G$.  
\end{lem}

\begin{proof}
Let $R=\langle \rho \rangle$. Let $n=q_1\cdots q_s$ where each $q_i$ is prime except that one may be $4$. Since the factorization we have provided is the prime power decomposition of $n$, by the Chinese Remainder theorem $\langle \rho\rangle=\langle \rho_1, \ldots, \rho_s\rangle$ where for each $i$, $\rho_i=\rho^{n/q_i}$ has order $q_i$. 

First we claim that our assumption about the blocks implies that $G$ is isomorphic to a subgroup of $\Sym(q_1) \times \cdots \times \Sym(q_s)$. By hypothesis, we have block systems $\mathcal B_{q_1}, \ldots, \mathcal B_{{q_s}}$; observe that since these are also blocks of $R$, $\mathcal B_{q_i}$ consists of the orbits of the subgroup of $R$ that has order $q_i$. Since we can identify any point $x$ with the unique $s$-tuple of blocks $(B_{x,1}, \ldots, B_{x,s})  \in \mathcal B_{q_1} \times \cdots \times \mathcal B_{q_s}$ such that $\bigcap_{1 \le i \le s}B_{x,i} =\{x\}$, we see that $G$ is isomorphic to a subgroup of $\Sym(q_1) \times \cdots \times \Sym(q_s)$, as claimed.

Next observe that for any $i$, if $q_i$ is prime, then since $G$ is solvable, the projection of $G$ into $\Sym(q_i)$ must also be solvable, so must actually be a subgroup of $\AGL(1,q_i)$. This has a unique (cyclic) subgroup of order $q_i$. The only other situation that may arise is $q_i=4$; in this case $G$ must project to a solvable subgroup of $\Sym(4)$ that contains a $4$-cycle (the projection of $R$), so is cyclic or dihedral. In either case we again have a unique cyclic subgroup of order $4$. 

Observe now that any regular cyclic group in $G$ can only arise as the direct product of regular cyclic subgroups in each $\Sym(q_i)$-factor. Since the regular cyclic subgroups in each factor are unique, so is their direct product $R$.
\end{proof}

The next lemma is well-understood and easy but combines some basic facts about block systems in the presence of a cyclic group that are important to understand in this paper. In particular, when a regular cyclic subgroup is present, we may be careless about specifying that block systems are normal since this will always be the case.

\begin{lem}\label{normal intersections}
Suppose that $R\le G$ is cyclic (using Notation~\ref{notn1}). Then every block system of $G$ whose blocks are contained in the orbits of $R$ is normal.

Furthermore, if $G$ has block systems with blocks of sizes $k_1$ and $k_2$ respectively, then $G$ has a block system with blocks of size $\gcd(k_1,k_2)$, and one with blocks of size $\textrm{lcm}(k_1,k_2)$.
\end{lem}

\begin{proof}
A block system $\mathcal B$ of $G$ is normal if and only if $\fix_G(\mathcal B)$ is transitive on the blocks of $\mathcal B$. Since $R\le G$, $R$ must preserve the partition $\mathcal B$, but since $R$ is cyclic, the only partitions it preserves are orbits of its subgroups.
Thus, $\mathcal B$ must consist of the orbits of some subgroup of $R$. Since this subgroup of $R$ lies inside $\fix_G(\mathcal B)$ and is acting transitively on these orbits, the system is normal.

Let $R=\langle \rho\rangle$, and let the given normal block systems of $G$ be $\mathcal B_{k_1}$ and $\mathcal B_{k_2}$. Since $\mathcal B_{k_1}$ and $\mathcal B_{k_2}$ are also block systems of $R$, they must be the orbits of $\langle \rho^{n/k_1}\rangle$ and $\langle \rho^{n/k_2}\rangle$, respectively. Let $B \in \mathcal B_{k_1}$, and let $C \in \mathcal B_{k_2}$ such that $D=B \cap C \neq \emptyset$. Since $D$ is an intersection of blocks of $G$, it is also a block of $G$, so must be part of some block system $\mathcal D$ of $G$. The elements of $D$ are in the intersection of an orbit of $\langle \rho^{n/k_1}\rangle$ with an orbit of $\langle \rho^{n/k_2}\rangle$, which is an orbit of $\langle \rho^{n/\gcd(k_1,k_2)}\rangle$. Thus, $\mathcal D$ has blocks of size $\gcd(k_1,k_2)$.

Also, $\langle \rho^{n/k_1},\rho^{n/k_2}\rangle$ has order $\textrm{lcm}(k_1,k_2)$. Its orbits consist of all blocks of $\mathcal B_{k_2}$ that intersect some fixed block of $\mathcal B_{k_1}$. Since $\mathcal B_{k_1}$ and $\mathcal B_{k_2}$ are block systems of $G$, so are these sets.
\end{proof}

The next result in this section is rather more technical, and requires us to introduce some definitions that will be important throughout the paper.

When we have block systems, it is useful to have notation for the situation where the blocks of one are subsets of the blocks of the other.

\begin{definition}
Let $G$ admit block systems $\mathcal B$ and $\mathcal C$. If every block of $\mathcal C$ is a union of blocks of $\mathcal B$ then we write $\mathcal B \preceq \mathcal C$ and say that $\mathcal B$ \textbf{refines} $\mathcal C$. If the blocks of $\mathcal B$ are strictly smaller than the blocks of $\mathcal C$ and $\mathcal B \preceq \mathcal C$, then we write $\mathcal B \prec \mathcal C$.
\end{definition}

\begin{definition}
For an integer $n$, $\Omega(n)$ denotes the number of (not necessarily distinct) prime factors in a prime factorization of $n$.

Let $G$ be a permutation group of degree $n$, and let $m=\Omega(n)$. We say that a sequence 
$$\mathcal B_0\prec \mathcal B_1 \prec \cdots \prec \mathcal B_m$$
of block systems of $G$ is a \textbf{\mathversion{bold}normal $m$-step imprimitivity sequence} if for each $0 \le i \le m$, $\mathcal B_i$ is a normal block system for $G$.

If $G$ admits a normal $m$-step imprimitivity sequence then we say that $G$ is \textbf{\mathversion{bold}normally $m$-step imprimitive}.
\end{definition}

These sequences can be defined in broader contexts, but this definition covers the only context in which we use them. Notice that when $m=\Omega(n)$, the blocks of $B_0$ are singletons; $\mathcal B_m$ consists of a single block; and for each $0 \le i \le m-1$, the index of $\mathcal B_i$ in $\mathcal B_{i+1}$ (by which we mean the number of blocks of $\mathcal B_i$ that lie within any block of $\mathcal B_{i+1}$) is prime.

When we have a normal $m$-step imprimitivity sequence and a group generated by two regular subgroups, we can choose to work in a solvable subgroup.

\begin{lem}\label{solvable}
Let $n$ be a positive integer, with $m=\Omega(n)$. Let $R_1, R_2$ be regular permutation groups acting on $\Omega$.
Suppose that $G=\langle R_1, R_2\rangle$ is normally $m$-step imprimitive, and that each block system in the normal $m$-step imprimitivity sequence is a normal block system for $R_1$ and $R_2$.

If $G_0$ is a minimal subgroup of $G$ that contains both $R_1$ and some $g^{-1}R_2g$ where $g \in G$, then $G_0$ is solvable.
\end{lem}

\begin{proof}
We prove this by induction on $m$. If $m=1$ then $R_1 \cong \mathbb Z_p \cong R_2$ for some prime $p$, and since $G \le \Sym(p)$ these are Sylow $p$-subgroups of $G$. By Sylow's theorems, there is some $g \in G$ such that $g^{-1}R_2g=R_1$. Therefore $R_1$ is the unique possible choice for $G_0$ to achieve minimality. This implies $G_0 \cong \mathbb Z_p$ is solvable.

Assume now that $m>1$, and that the result holds for any $n'$ with $\Omega(n')<m$. 

Let $$\mathcal B_{n_0} \prec \mathcal B_{n_1} \prec \cdots \prec \mathcal B_{n_m}$$
be a normal $m$-step imprimitivity sequence for $G$; since $G_0\leq G$, it also admits each of these as block systems.  By hypothesis, they are normal block systems of $R_1$ and therefore also normal block systems of $G_0$. They are also normal block systems of $R_2$ by hypothesis.  Let $g\in G$. Since $\fix_{R_2}(\mathcal B_{n_i}) \le \fix_G(\mathcal B_{n_i}) \trianglelefteq G$, $g^{-1}\fix_{R_2}(\mathcal B_{n_i})g \le \fix_G(\mathcal B_{n_i})$. Since $g^{-1}\fix_{R_2}(\mathcal B_{n_i})g=\fix_{g^{-1}R_2g}(\mathcal B_{n_i})$ for every $0 \le i \le m$, they are also normal block systems for $g^{-1}R_2g$.

Since $R_1$ and $g^{-1}R_2g$ are acting regularly, $\fix_{R_1}(\mathcal B_{n_1})$ and $\fix_{g^{-1}R_2g}(\mathcal B_{n_1})$ each have order $p$ (where $p=n_1$ is prime). By Sylow's theorems, there is some $\delta \in \fix_{G_0}(\mathcal B_{n_1})$ such that $\fix_{R_1}(\mathcal B_{n_1})$ and $\delta^{-1}\fix_{g^{-1}R_2g}(\mathcal B_{n_1})\delta=\fix_{\delta^{-1}g^{-1}R_2g\delta}(\mathcal B_{n_1})$ both lie in some Sylow $p$-subgroup $P$ of $\fix_{G_0}(\mathcal B_{n_1})$. By the minimality of $G_0$ we must have $G_0\le \langle R_1, \delta^{-1}g^{-1}R_2g\delta\rangle$.

For $R \in \{R_1, \delta^{-1}g^{-1}R_2g\delta\}$, since $R$ is regular and $p$ is prime, $\fix_R(\mathcal B_{n_1})=\langle r\rangle$ for some semiregular element $r \in R$ of order $p$. Observe that $\fix_R(\mathcal B_{n_1})=\langle r\rangle$ is normal in $R$. Also, $P$ is an elementary abelian $p$-group of rank at most $n/p$ contained in $P_1=\langle r\vert_B: B \in \mathcal B_{n_1}\rangle$. Since any other Sylow $p$-subgroup of $\fix_{G_0}(\mathcal B_{n_1})$ that contains $r$ must also lie in $P_1$, and therefore together with $P$ would generate a larger $p$-group, $P$ must be the unique Sylow $p$-subgroup of $\fix_{G_0}(\mathcal B_{n_1})$ that contains $r$. Since $R$ normalizes both $\langle r\rangle$ and $\fix_{G_0}(\mathcal B_{n_1})$, this implies that 
 $P$ is normalized by $R$. Since this is true for each $R \in \{R_1, \delta^{-1}g^{-1}R_2g\delta\}$ we conclude $P \triangleleft G_0$. 
 
Clearly $\fix_{G_0}(\mathcal B_{n_1})$ is isomorphic to a subgroup of $(\Sym(p))^{n/p}$; the normality of $P$  implies that $\fix_{G_0}(\mathcal B_{n_1})$ is isomorphic to a subgroup of $\AGL(1,p)^{n/p}$ and is therefore solvable.

Consider $G_0/\mathcal B_{n_1}$. This must be a minimal subgroup of $G/\mathcal B_{n_1}$ that contains both $R_1/\mathcal B_{n_1}$ and $\delta^{-1}g^{-1}R_2g\delta/\mathcal B_{n_1}$, each of which is acting regularly on $\Omega/\mathcal B_{n_1}$. It is also $(m-1)$-step imprimitive, and each $\mathcal B_{n_i}$ is a normal block system for $R_1/\mathcal B_{n_1}$ and $\delta^{-1}g^{-1}R_2g\delta$. Therefore by our inductive hypothesis, $G_0/\mathcal B_{n_1}$ is solvable. Now, $G_0 \le (G_0/\mathcal B_{n_1}) \wr (\Stab_{G_0}(B_{n_1}))^{B_{n_1}}$  by the Embedding Theorem. As $G_0$ is regular, $\Stab_{B_0}(B_{n_1}) = \fix_{G_0}({\cal B})$, and so $G_0$ is contained in  the wreath product of two solvable groups, so is solvable.
\end{proof}

We finish this section by showing that whenever we have a group of almost square-free degree that is normally $m$-step imprimitive, a cyclic action, and a normal block system, we can find a normal $m$-step imprimitivity sequence that includes the given system.

\begin{lem}\label{sequence with system}
Suppose that $n$ is an integer with $\Omega(n)=m$, and $G$ a permutation group of degree $n$ that admits a normal $m$-step imprimitivity sequence. Suppose also that for some $0 \le i <j \le m$, $\fix_G(\mathcal B_{n_j})/\mathcal B_{n_i}$ has a semiregular cyclic subgroup of order $n_j/n_i$, and $\mathcal C$ is a normal block system for $G$ such that $\mathcal B_{n_i} \preceq \mathcal C\preceq \mathcal B_{n_j}$.

Then $G$ admits a normal $m$-step imprimitivity sequence that includes $\mathcal C$.
\end{lem}

\begin{proof}
Let $R$ be the (semi)regular cyclic subgroup of $G$ that we have assumed exists.  It suffices to prove this with $i=0$ and $j=m$ (in any other case we consider the action of $\fix_G(\mathcal B_{n_j})/\mathcal B_{n_i}$ instead of the action of $G$ - this reduction uses the existence of $R$).  For $0 \le k \le m$ let $R_k$ be the subgroup of  $R$  whose orbits are the blocks of $\mathcal B_{n_k}$. 

Observe that since  $R$  admits $\mathcal C$, $\mathcal C$ must consist of the orbits of some subgroup  $R'$  of $R$. We also must have $R_0\cap R' =\{1\}$, $R_m\cap R'=R'$, and for each $1 \le k \le m$, either $R_k \cap R'=R_{k-1}\cap R'$, or $|R_k\cap R' : R_{k-1} \cap R'|$ is prime. 

Take $i_0=0$, and for $1 \le k \le \Omega(|R'|)$, choose $i_k$ so that $|R_{i_k}\cap R': R_{i_{k-1}} \cap R'|$ is prime, and let $R_{k}'=R_{i_k}\cap R'$. For $\Omega(|R'|) <k \le m$, let $R_k'=\langle R_{k-1}', R_\ell\rangle$, where $\ell$ is as small as possible such that $R_\ell \not\le R_{k-1}'$. Observe that this implies $|R_k':R_{k-1}'|$ is prime in both situations.

We claim that for each $0 \le k \le m$, the orbits of $R_k'$ are a normal block system $\mathcal C_k$ for $G$. This follows from Lemma~\ref{normal intersections}: for $1 \le k \le \Omega(|R'|)$, $\mathcal C_k$ is formed by taking intersections of blocks of $\mathcal B_{n_{i_k}}$ with $\mathcal C$, while for $k>\Omega(|R'|)$, $\mathcal C_k$ is formed by taking unions of blocks of some $\mathcal B_{n_\ell}$ that have nontrivial intersection with a block of $\mathcal C$. The normality of these blocks follows from the fact that $\fix_G(\mathcal C_k)$ contains $R_k'$.
\end{proof}

\section{External pronormality}

In this section we prove three results about groups of degree $pq$ that have regular cyclic subgroups. In each case, we come up with a condition that ensures that any two regular cyclic subgroups in the group are conjugate. This has a very similar flavour to the DCI property, but is stronger: we end with conjugacy in the group itself, not in its $2$-closure. 

\begin{definition}
Let $G\le \Sym(n)$ be a group and $H\le G$.  We say that $H$ is {\bf externally pronormal} in $G$ if whenever $\delta\in \Sym(n)$ such that $\delta^{-1}H\delta\le G$, then there is $\gamma\in \la H,\delta^{-1}H\delta\ra$ such that $H = \gamma^{-1}\delta^{-1}H\delta\gamma$.
\end{definition}

Note that this is a stronger property than $H$ being pronormal in $G$, as it applies to any two subgroups of $G$ that are permutation isomorphic (i.e., conjugate in $\Sym(n)$), not just subgroups that are conjugate in $G$.

\begin{lem}\label{fixer central p}
Let $n=pq$, and $R\le G$ with $R=\langle \rho\rangle$.  If $\langle \rho^q \rangle$ is central in $G$, then $R$ is externally pronormal in $G$.
\end{lem}

\begin{proof}
Let $\delta\in \Sym(pq)$ such that $\delta^{-1}R\delta\le G$, and let $G_1=\langle R, \delta^{-1}R\delta\rangle$. Since $\langle \rho^q\rangle$ is central in $G$, it is normal in $G$, and its orbits form a normal block system $\mathcal B$ of $G$ (and of $G_1$) with blocks of size $p$, that is also a block system of $R$ and of $\delta^{-1}R\delta$. Since $\delta^{-1}R\delta$ is regular and cyclic, as noted in Lemma~\ref{normal intersections} $\mathcal B$ is in fact a normal block system for $\delta^{-1}R\delta$ also.

As noted earlier, since $R$ and $\delta^{-1}R\delta$ are regular and $\mathcal B$ is a normal block system for each, $R/{\cal B}$ and $\delta^{-1}R\delta/{\cal B}$ are also regular. These actions have degree $q$, and since the groups are regular the groups have order $q$.  As a Sylow $q$-subgroup of $\Sym(q)$ has order $q$, both $R/{\cal B}$ and $\delta^{-1}R\delta/{\cal B}$ are Sylow $q$-subgroups of $G_1/{\cal B}$.   Hence there exists $\gamma\in G_1$ such that $\gamma^{-1}\delta^{-1}R\delta\gamma/{\cal B} = R/{\cal B}$. Set $\rho_1=\gamma^{-1}\delta^{-1}\rho\delta\gamma$, $R_1=\langle \rho_1\rangle$, and $G_2=\langle \rho,\rho_1\rangle$. We will now show $G_2=R$, which implies $R=\gamma^{-1}\delta^{-1}R\delta\gamma$, completing the proof.

Certainly, $\langle \rho^q \rangle$ is the Sylow $p$-subgroup of $R$.  By hypothesis $\rho^q$ is central in $G$, so $\rho^q$ centralizes $\rho_1$.  As a regular abelian group is self-centralizing \cite[Corollary 2.2.18]{Book}, we see that $\rho^q\in R_1$, so we must have $$\langle \rho^q \rangle =\langle \rho_1^q\rangle=\fix_{G_2}(\mathcal B).$$

Let $x$ be a point of the set being acted upon. Suppose that $h \in G_2$ fixes $x$. Recalling that $R_1/{\cal B} = R/{\cal B}$ is regular,  we must have $h \in \fix_{G_2}(\mathcal B)$, but this is the central subgroup $\langle \rho^q\rangle$, which is semiregular, so $h$ must be the identity. This implies that $G_2$ is regular. Since $R \le G_2$ is regular, we must have $G_2=R$, as claimed.
\end{proof}

\begin{lem}\label{fixer order p}
Let $n=pq$, and $R\le G$ cyclic. Suppose that $G$ has a normal block system ${\cal B_p}$.  If $\fix_G({\cal B_p})$ has a Sylow $p$-subgroup of order $p$, then $R$ is externally pronormal in $G$.  
\end{lem}

\begin{proof}
Let $\delta\in \Sym(pq)$ such that $\delta^{-1}R\delta\le G$.  Let $R=\langle \rho \rangle$. Then $\langle \rho^q\rangle \le \fix_G(\mathcal B_p)$ has order $p$ so is a Sylow $p$-subgroup, and so is $\langle \delta^{-1}\rho^q\delta\rangle$. So there is some $\gamma \in \fix_G(\mathcal B_p)$ such that $\langle\gamma^{-1}\delta^{-1}\rho^q\delta\gamma\rangle=\langle \rho^q\rangle$. This is now central in $\langle \rho, \gamma^{-1}\delta^{-1}\rho\delta\gamma\rangle$. The result  follows from Lemma~\ref{fixer central p}.
\end{proof}

\begin{lem}\label{p small}
Let $n=pq$, and $R\le G$ cyclic. Suppose that $G$ has a normal block system ${\cal B_p}$.  If $p < q$, then $R$ is externally pronormal in $G$.
\end{lem}

\begin{proof}
Let $\delta\in \Sym(pq)$ such that $\delta^{-1}R\delta\le G$, and let $R=\langle \rho\rangle$. Let $R_1=\langle \rho_1\rangle$ be any other cyclic subgroup of $G$. Let $Q$ be a Sylow $q$-subgroup of $\langle R, R_1\rangle$ that contains $\rho^p$. Using Sylow's Theorems, let $\delta \in \langle R,R_1\rangle$ be such that $\delta^{-1} \rho_1^p\delta \in Q$. 
Using the orbit-stabilizer theorem, the order of $Q$ must be a power of $q$ no bigger than $pq$; since $pq<q^2$ and $R$ has a subgroup of order $q$, $Q$ must have order $q$. Furthermore, the orbits of $Q$ are a normal block system with blocks of size $q$ for $\langle R,R_1\rangle$. Now  applying Lemma~\ref{fixer order p} to the group $\langle R, R_1\rangle $ with the roles of $p$ and $q$ reversed completes the proof.
\end{proof}

\section{Switchability in the general context}

The results and definitions in this section are quite technical, and so it will be worthwhile to discuss what inspired them.  They are designed with conjugations of isomorphic regular groups that have ``large" cyclic subgroups in mind (indeed, the context we use them for within this paper), and are done ``locally" in exactly the way one would conjugate regular cyclic subgroups ``locally".  Thus we will first discuss what this means for regular cyclic subgroups.  The hypotheses and definitions that follow are then designed to mimic the case of regular cyclic subgroups.  

So, let $R_1$ and $R_2$ be regular cyclic subgroups of order $n$ and $G\le \Sym(n)$ such that $\la R_1,R_2\ra\le G$.  We are interested in the situation where $G$ has a block system ${\cal C}$ with blocks of size $pq$, where $p$ and $q$ are distinct primes, and $G$ also has a block system ${\cal B}\prec{\cal C}$ with ${\cal B}$ having blocks of size $p$.  In this case, $\fix_{R_1}({\cal C})$, $\fix_{R_1}({\cal B})$, $\fix_{R_2}({\cal C})$, and $\fix_{R_2}({\cal B})$ are all semiregular subgroups of $R_1$ or $R_2$ of orders, respectively, $pq$, $p$, $pq$, and $p$.  What we would like to do in this situation is find $\delta\in G$ such that $(\delta^{-1}\fix_{R_2}({\cal C})\delta)^C = \fix_{R_1}({\cal C})^C$ for every $C\in {\cal C}$.  (Here and throughout the paper, when $C$ is a set that is fixed by some group $H$ or some element $h \in H$, we use $H^C$ or $h^C$ to indicate the restriction of $H$ or $h$ to that set.) That is, to conjugate $R_2$ so that $\fix_{\delta^{-1}R_2\delta}({\cal C})$ in its action on a block of $C\in{\cal C}$ is the same subgroup as the induced action of $\fix_{R_1}({\cal C})$. We are able to do this when $R_1$ and $R_2$ are cyclic.  It turns out in the general case, where $R_1$ and $R_2$ need not be cyclic, that the only additional hypothesis we will need is that $\fix_{R_1}({\cal C})$ and $\fix_{R_2}({\cal C})$ are nevertheless semiregular of order $pq$. 

While we will not prove this here (as we are sketching the motivation), the group $\la R_1,\delta^{-1}R_2\delta\ra$ will be permutation isomorphic to a subgroup of $\Sym(k)\wr N(pq)$, where $k = n/(pq)$ and $N(pq) = N_{\Sym(pq)}((\Z_{pq})_L)$.  The group $G_1=\la R_1,\delta^{-1}R_2\delta\ra$ not only still has ${\cal B}$ as a block system (as $G_1 \le G$), but will also have a normal block system ${\cal D}$ with blocks of size $q$.  This procedure of conjugating $R_2$ by some $\delta$ so that the resulting group $\la R_1,\delta^{-1}R_2\delta\ra$ has blocks of size $q$, we think of as making $p$ and $q$ ``switchable", as to start with we had blocks of size $p$ inside blocks of size $pq$, and, after conjugating, we can ``switch" to blocks of size $q$ (i.e. the roles of $q$ and $p$ can be switched) inside the blocks of size $pq$.  This ``making things switchable" is usually done by conjugating the action of $\fix_{R_2}({\cal C})$ on one block of ${\cal C}$ at a time, so to begin with, we want sufficient conditions to allow us to make $p$ and $q$ switchable in regular cyclic subgroups of order $pq$. 

Alspach and Parsons \cite{AlspachP1979} showed that any two regular cyclic subgroups of the automorphism group of a circulant graph $\Gamma$ on $pq$ vertices are conjugate in $\Aut(\Gamma)$.  In our terminology, one of the things they showed was that if $R_1$ and $R_2$ are regular cyclic subgroups of $\Aut(\Gamma)$ and $\la R_1,R_2\ra$ has blocks of size $p$, then $p$ and $q$ can be made switchable by an element of $G = \Aut(\Gamma)$.  Thus some of the results below can be extracted from their work.  We will also very much care when the switchability can be made within just $\la R_1,R_2\ra$ (and so has nothing to do with combinatorics), and when combinatorial information is required.  Finally, typically rather than saying $p$ and $q$ can be made switchable, we say that ${\cal B}$ and ${\cal D}$ are made switchable.  In the general setting it would be inappropriate and misleading to say that $p$ and $q$ can be made switchable, since there might be other block systems with blocks of size $p$ or $q$ that cannot be made switchable. The following definition is designed to capture when switchability can be achieved, in the most general situation, in $\la R_1,R_2\ra$.

\begin{definition}\label{switched}
Let $n$ be a positive integer, and $H_1, H_2\le \Sym(n)$ transitive. Suppose there is some $\delta \in \Sym(n)$ such that $\delta^{-1}H_2\delta \le H_1$.  Let $G = \la H_1,H_2\ra$ admit normal block systems ${\cal B_p}\prec{\cal B_{pq}}$, so $pq \mid n$. 

If there exists $\gamma\in G$ such that $G_1=\la H_1,\gamma^{-1}H_2\gamma\ra$ has a normal block system
${\cal B_q}\prec{\cal B_{pq}}$, we will then say that ${\cal B_p}$ and ${\cal B_q}$  {\bf can be made switchable} in $G$. 

If $\gamma$ is the identity, then for ease of notation we say that $\mathcal B_p$ and $\mathcal B_{q}$  \textbf{are switchable} in $G$.
\end{definition}

Note that for this to be achievable, $H_1$ must already admit the normal block system $\mathcal B_q$. This means that the block system $\mathcal B_q$ does exist from the beginning (it is not produced by $\gamma$) although it may not be a block system of $G$. Notice also that if $\mathcal B_q$ is a normal block system for $H_1$ and also admitted by $G$ then it is a normal block system for $G$.

Using the language of the discussion with which we began this section, we think of $H_1$ as $R_1$, and $H_2$ as $R_2$. We allow the possibility that $H_1$ and/or $H_2$ may not be regular, although in our applications within this paper $H_2$ will typically be regular.   

We will now determine conditions (specifically relating to externally pronormal groups) that imply switchability in this general context.
Rather than proving directly that two block systems can be made switchable in a group, the following lemma provides a group-theoretic characterization that implies switchability. 

\begin{lem}\label{switch-equiv}
Let $n$ be a positive integer, and $H_1, H_2\le \Sym(n)$ transitive. Suppose there is some $\delta \in \Sym(n)$ such that $\delta^{-1}H_2\delta \le H_1$.   Let $G = \la H_1,H_2\ra$ admit normal block systems ${\cal B_p}\prec{\cal B_{pq}}$.  

Suppose  that for $i=1,2$ there is $\sigma_i\in\fix_{H_i}({\cal B_{pq}})$ such that $\sigma_i$ is semiregular of order $pq$, and $\la\sigma_i\ra\trianglelefteq H_i$.  

If there exists $\gamma\in G$ such that for $G_1=\la H_1,\gamma^{-1}H_2\gamma\ra$ we have $$\la\sigma_1\vert_C:C\in{\cal B_{pq}}\ra\cap G_1\trianglelefteq G_1,$$ then $G_1$ has a normal block system $\mathcal B_q \prec \mathcal B_{pq}$, and therefore $\mathcal B_p$ and $\mathcal B_q$ can be made switchable in $G$.
\end{lem}

\begin{proof}
Let $K=\la\sigma_1\vert_C:C\in{\cal B_{pq}}\ra$.
As $K$ is a direct product isomorphic to $(\Z_{pq})^{n/pq}$, a Sylow $q$-subgroup of $K$ is isomorphic to a direct product $\Z_q^{n/pq}$.  Hence a Sylow $q$-subgroup $Q$ of $K\cap G_1$ is isomorphic to a direct product $\Z_q^m$ for some $1\le m\le n/pq$. (The lower bound comes from $\sigma_1^p \in K$.)

Since $K\cap G_1$ is abelian, each of its Sylow subgroups is unique and so characteristic, so $K\cap G_1 \trianglelefteq G_1$ implies $Q \trianglelefteq G_1$.  Now the orbits of $Q$, which are also the orbits of a Sylow $q$-subgroup of $\la\sigma_1\ra$, form a normal block system ${\cal B_q}$ of $G_1$ with blocks of size $q$.  
\end{proof}

The next result gives some sufficient conditions for switchability to be achieved. 

\begin{lem}[The Switchability Lemma]\label{switch 1} Let $n$ be a positive integer, and $H_1, H_2\le \Sym(n)$ transitive. Suppose there is some $\delta \in \Sym(n)$ such that $\delta^{-1}H_2\delta \le H_1$.   Let $G = \la H_1,H_2\ra$ admit normal block systems ${\cal B_p}\prec{\cal B_{pq}}$. 

Suppose  that for $i=1,2$ there is $\sigma_i\in\fix_{H_i}({\cal B_{pq}})$ such that $\sigma_i$ is semiregular of order $pq$, and $\la\sigma_i\ra\trianglelefteq H_i$.  

If $\la\sigma_1\ra^C$ is externally pronormal in $\la\sigma_1,\sigma_2\ra^C$ for every $C\in{\cal B_{pq}}$, then there is $\gamma\in \fix_G({\cal B_{pq}})$ such that 
$\la H_1,\gamma^{-1}H_2\gamma\ra$ has a normal block system ${\cal B_q}\prec{\cal B_{pq}}$, so $\mathcal B_p$ and $\mathcal B_q$ can be made switchable in $G$. 
\end{lem}

\begin{proof}
We claim that we can conjugate $\sigma_2$ by an element of $\langle \sigma_1, \sigma_2\rangle$ so that on any block of $\mathcal C$, the conjugate of $\sigma_2$ has the same action as some element of $\langle \sigma_1\rangle$ (but which element may vary). (Note that $\sigma_1,\sigma_2 \in \fix_G(\mathcal B_{pq})$.)

Label the elements of ${\cal B_{pq}}$ as  $\{C_i:i\in\Z_{n/pq}\}$.  By hypothesis $\la\sigma_1\ra^{C_0}$ is externally pronormal in $\la\sigma_1,\sigma_2\ra^{C_0}$, so
there exists $\gamma_0\in\la \sigma_1,\sigma_2\ra$ such that $(\gamma_0^{-1}\sigma_2\gamma_0)^{C_0}\in\la\sigma_1\ra^{C_0}$.  

Let $0 \le i \le n/pq-2$, and assume inductively that there is some $\delta_i \in \langle \sigma_1, \sigma_2\rangle$ such that for $0 \le j \le i$, $$(\delta_i^{-1}\sigma_2\delta_i)^{C_j} \in \langle \sigma_1 \rangle ^{C_j}.$$ (If $i=0$ then we take $\delta_0=\gamma_0$.)
As $\la\sigma_1\ra^{C_{i+1}}$ is externally pronormal in $\la\sigma_1,\sigma_2\ra^{C_{i+1}}$, there exists $\gamma_{i+1}\in\la \sigma_1,\delta_i^{-1}\sigma_2\delta_i\ra$ such that $$(\gamma_{i+1}^{-1}\delta_i^{-1}\sigma_2\delta_i\gamma_{i+1})^{C_{i+1}}\in\la\sigma_1\ra^{C_{i+1}}.$$  As $\gamma_{i+1}\in\la\sigma_1,\delta_i^{-1}\sigma_2\delta_i\ra$, we see that $(\gamma_{i+1}^{-1}\delta_i^{-1}\sigma_2\delta_i\gamma_{i+1})^{C_j}\in\la\sigma_1\ra^{C_j}$ for each $0 \le j \le i$, completing the inductive step with $\delta_{i+1}=\delta_i\gamma_{i+1}$.  Now taking $\gamma=\delta_{n/pq-1}$, we see that there is $\gamma\in\la\sigma_1,\sigma_2\ra$ such that $(\gamma^{-1}\sigma_2\gamma)^{C_i}\in\la\sigma_1\ra^{C_i}$ for every $C_i\in{\cal C}$. This completes the proof of our claim. 

Now we will show that $G_1=\langle H_1, \gamma^{-1}H\gamma\rangle$ admits a normal block system $\mathcal B_q$ with the desired properties.

Consider the subgroup $K = \la\sigma_1\vert_C:C\in{\cal B_{pq}}\ra\cap G_1\le\fix_{G_1}({\cal B_{pq}})$. We will show that $K \trianglelefteq G_1$.
 It is straightforward to show that as $\la\sigma_1\ra\trianglelefteq H_1$ and $K \le \fix_G(\mathcal B_{pq})$,  $H_1$ normalizes $K$.  Similarly, $\gamma^{-1}H_2\gamma$ normalizes $\gamma^{-1}\la\sigma_2\ra\gamma$ and by the claim we proved above, $K=\langle  \gamma^{-1}\sigma_2\gamma\vert_C: C \in \mathcal B_{pq}\rangle \cap G_1$.  We conclude that $\gamma^{-1}H_2\gamma$ also normalizes $K$, and therefore $K\trianglelefteq G_1$. Now Lemma~\ref{switch-equiv} completes the proof.
\end{proof}

When block systems can be made switchable, it allows us to choose, within a block system with blocks of size $pq$, whether we focus on the smaller block system that has blocks of size $p$, or the one that has blocks of size $q$. This is a useful tool, but it is important to show that the process of conjugating a group to make block systems switchable does terminate, and to have a term for a group in which this process is complete.  Note that in practice, when considering switchability we are often looking at the action of $G$ not on the points of $\Omega$, but on the blocks of some normal block system, say $\mathcal B_k$. So in general the block systems that are being made switchable are $\mathcal B_{kp}$ and $\mathcal B_{kq}$ for some $k$.

\begin{definition}\label{fully switched}
Let $n$ be a positive integer, and $H_1, H_2\le \Sym(n)$ transitive. Suppose there is some $\delta \in \Sym(n)$ such that $\delta^{-1}H_2\delta \le H_1$.  We say that $G = \la H_1,H_2\ra$ is {\bf fully switchable} if, whenever 
\begin{itemize}
\item $G$ has normal block systems ${\cal B_k}\prec{\cal B_{kp}}\prec{\cal B_{kpq}}$ and 
\item $H_1$ has a normal block system $\mathcal B_{kq}$ with ${\cal B_k}\prec{\cal B_{kq}}\prec{\cal B_{kpq}}$ 
\end{itemize}
such that $\mathcal B_{kp}$ and $\mathcal B_{kq}$ can be made switchable in $G$, then $G$ admits the normal block system $\mathcal B_{kq}$ of $H_1$; that is, $\mathcal B_{kp}$ and $\mathcal B_{kq}$ are switchable in $G$.
\end{definition}

We now show that we can always reach a fully switchable group.

\begin{lem}\label{switched lemma}
Let $n$ be a positive integer, and $H_1, H_2\le \Sym(n)$ transitive. Suppose there is some $\delta \in\Sym(n)$ such that $\delta^{-1}H_2\delta \le H_1$.  Let $G = \la H_1,H_2\ra$.  Then there exists $\gamma\in G$ such that $\la H_1,\gamma^{-1}H_2\gamma\ra$ is fully switchable.
\end{lem}

\begin{proof}
Suppose that $\mathcal B_{kq}$ is a normal block system of $H_1$ but is not a normal block system of $G$, and also that $G$ admits normal block systems $\mathcal B_k \prec \mathcal B_{kp} \prec \mathcal B_{kpq}$ with all of the hypotheses  of Definition~\ref{fully switched}  satisfied. Then there is some $\gamma_1 \in G$ such that $\mathcal B_{kp}/\mathcal B_k$ and $\mathcal B_{kq}/\mathcal B_k$ are made switchable by $\gamma_1/\mathcal B_k$. 

Take  $G_1=\langle H_1,\gamma_1^{-1}H_2\gamma_1\rangle$. By the definition of $\mathcal B_{kp}/\mathcal B_k$ and $\mathcal B_{kq}/\mathcal B_k$ being made switchable by $\gamma_1/\mathcal B_k$, $\mathcal B_{kq}/\mathcal B_k$  is a normal block system of $G_1/\mathcal B_k$. This implies that  $\mathcal B_{kq}$ is a normal block system of $G_1$.

If $G_1$ is not fully switchable, we repeat this process to obtain $G_2$, etc. The number of normal block systems $H_1$ admits is bounded by the number of its normal subgroups, which is finite.  For every $i \ge 1$ the group $G_i$ admits at least $i$ block systems of $H_1$ that were not admitted by $G$. Therefore, this process must terminate. The terminal group must be fully switchable.
\end{proof}

\begin{cor}\label{switched cor}
Let $n$ be a positive integer, and $H_1, H_2\le \Sym(n)$ transitive. Suppose there is some $\delta \in\Sym(n)$ such that $\delta^{-1}H_2\delta \le H_1$.  Let $H=\langle H_1, H_2\rangle$.  If $G \le H$ is minimal subject to the condition that there is some $h \in H$ such that $G=\langle H_1,h^{-1}H_2h\rangle$, then $G$ is fully switchable.
\end{cor}

\begin{proof}
If $G$ were not fully switchable, then by Lemma~\ref{switched lemma}, there is some $\gamma \in G$ such that $G'=\langle H_1, \gamma^{-1}h^{-1}H_2h\gamma\rangle$ is fully switchable, so $G' \neq G$. Since $H_1, h^{-1}H_2h \le G$ and $\gamma\in G$, we must have $G' <G$, contradicting the minimality of $G$.
\end{proof}

\section{Switchability in the cyclic and almost square-free context}

Although we wanted to present the concepts of switchability and fully switchable groups in the greatest generality that we could, in the context of much of the remainder of this paper we will only be considering the situation where $H_2=R$ is cyclic, and where $n$ is almost square-free. 
 In this context, some of the definitions and results from the previous section can be simplified in ways that make them much easier to apply.

\begin{definition}\label{p-switch}
Let $n$ be almost square-free, and $G=\langle R_1, R_2\rangle$ where $R_1$ and $R_2$ are cyclic. 

Suppose that whenever $G$ admits block systems $\mathcal B_{kp} \prec \mathcal B_{kpq}$, there exists $\gamma \in G$ such that $G_1=\langle R_1, \gamma^{-1}R_2\gamma\rangle$ admits $\mathcal B_{kq} \prec \mathcal B_{kpq}$. 

Then we say that $p$ and $q$ \textbf{can be made switchable} in $G$. If $G$ already admits $\mathcal B_{kq}$ then we say that $p$ and $q$ \textbf{are switchable} in $G$.
\end{definition}

If $n$ is divisible by $4$ then we need to be careful when using this definition that we make some kind of distinction between the two factors of $2$ that appear in its prime decomposition. However, since we will be working in the context of a regular cyclic subgroup, there is a unique subgroup (and therefore a unique block system) of any given order that divides the order of the group, so the notion of ``switching" the primes can be used carefully, and makes a lot of intuitive sense, as we explain now.

In the context of a group $G$ that admits a normal $m$-step imprimitivity sequence
$$B_{n_0}\prec B_{n_1}\prec \cdots\prec B_{n_m}$$
with primes that appear in the order $$p_1, p_2, \ldots, p_m,$$
the primes $p_i$ and $p_{i+1}$ being switchable in $G$ (where $1 \le i \le m-1$) is equivalent to saying that their order of appearance can be switched: that is,
$G$ admits a normal $m$-step imprimitivity sequence
$$B_{n_0}\prec B_{n_1}\prec\cdots \prec B_{n_{i-1}} \prec B_{p_{i+1}n_i/p_i}\prec B_{n_{i+1}}\prec\cdots \prec B_{n_m}$$
with primes that appear in the order $$p_1,  \ldots, p_{i-1},p_{i+1},p_i,p_{i+2},\ldots, p_m.$$

We are now ready to present a corollary of the Switchability Lemma~\ref{switch 1} that will be much easier to apply in our context.

\begin{cor}[The Switchability Corollary]\label{switch cor}
Let $n$ be almost square-free, and $G=\langle R_1, R_2 \rangle$ be fully switchable, where $R_1=\langle \rho_1\rangle$ and $R_2=\langle \rho_2\rangle$ are regular. Suppose that $G$ admits block systems $\mathcal B_k \prec \mathcal B_{kp}\prec \mathcal B_{kpq}$.
If any of the following hold:
\begin{itemize}
\item $p<q$; or
\item for every $C \in \mathcal B_{kpq}/\mathcal B_k$, either
\begin{itemize}
\item $(\fix_{\langle \rho_1^{n/pq},\rho_2^{n/pq}\rangle/\mathcal B_k}(\mathcal B_{kp}/\mathcal B_k))^C$ has a Sylow $p$-subgroup of order $p$; or
\item $(\langle \rho_1^{n/p}\rangle/\mathcal B_k)^C$ is central in $(\langle \rho_1^{n/pq},\rho_2^{n/pq}\rangle/\mathcal B_k)^C$,
\end{itemize}
\end{itemize}
then $p$ and $q$ are switchable in $G$.
\end{cor}

\begin{proof}
The desired conclusion is immediate from the Switchability Lemma~\ref{switch 1} together with the hypothesis that $G$ is fully switchable, so we need only show that all of the hypotheses of that lemma are satisfied.

Take $H_1=R_1/\mathcal B_k$ and $H_2=R_2/\mathcal B_k$. (Throughout, we consider only actions on the blocks of $\mathcal B_k$.) Since $R_1$ and $R_2$ are cyclic, all of their subgroups are normal; we take $\sigma_1=\rho_1^{n/pq}/\mathcal B_k$ and $\sigma_2=\rho_2^{n/pq}/\mathcal B_k$. It is clear that all of the hypotheses except the external pronormality are satisfied (any block systems are normal, and two regular cyclic groups are conjugate in the symmetric group).

We must show that $\langle\sigma_1\rangle^C$ is externally pronormal in $\langle \sigma_1,\sigma_2\rangle^C$ for every $C \in \mathcal B_{kpq}/\mathcal B_k$. To make this easier to see, we write everything as though $k=1$ (which is the effect of looking at the actions on $\mathcal B_k$). The arguments are the same for any $k$, but the extra notation makes them much harder to read.  So we need to show that $\langle \sigma_1\rangle^C$ is externally pronormal in $\langle \sigma_1,\sigma_2\rangle^C$ for every $C \in \mathcal B_{pq}$. 

If $p<q$, then external pronormality is given by Lemma~\ref{p small}. 

Given $C \in \mathcal B_{pq}$, if 
 $(\fix_{\langle \sigma_1,\sigma_2\rangle}(\mathcal B_{p}))^C$ has a Sylow $p$-subgroup of order $p$, then external pronormality is given by Lemma~\ref{fixer order p}. 
If $\langle \sigma_1^q\rangle^C$ is central in $(\langle \sigma_1,\sigma_2\rangle)^C$ then external pronormality is given by Lemma~\ref{fixer central p}.
\end{proof}

\section{Fixer systems in fully switchable groups}

The next lemma will show a direct relationship between two block systems being switchable, and the corresponding block-fixer systems. The results in this section apply to the more general situation where the action being described in the results is the action on the blocks of $\mathcal B_k$ for some normal block system $\mathcal B_k$. By applying them in situations where $G$ may be representing some $H/\mathcal B_k$ it suffices to prove them when $k=1$.

\begin{lem}\label{disappearing}
Suppose that $n$ is almost square-free, and $G=\langle R_1, R_2\rangle$ where $R_1, R_2$ are cyclic and $G$ is fully switchable. Suppose $G$ admits $\mathcal B_{p}\prec\mathcal B_{pq}$. Let $\mathcal E$ be the $\mathcal B_{p}$-fixer block system of $G$, and $\mathcal F$ be the $\mathcal B_{pq}/\mathcal B_{p}$-fixer block system of $G/\mathcal B_p$ (recall that $\mathcal F$ is a block system of $G$). Then:
\begin{enumerate}
\item $\mathcal B_{pq} \preceq \mathcal E$ if and only if $\mathcal B_{p}$ and $\mathcal B_{q}$ are switchable in $G$. \label{disappearing1}
\item If $\mathcal B_{p}$ and $\mathcal B_{q}$ are not switchable in $G$, then $\mathcal E \prec \mathcal F$.\label{disappearing2}
\end{enumerate}
\end{lem}

\begin{proof}
(\ref{disappearing1} $\Leftarrow$) If $\mathcal B_{p}$ and $\mathcal B_{q}$ are switchable, then by definition $G$ admits a normal block system $\mathcal B_{q}$ with blocks of size $q$. If $B_{p}, B_{p}' \in \mathcal B_{p}$ such that $B_{p},B_{p}'\subset B_{pq} \in \mathcal B_{pq}$ and $g \in \WStab_{G}(B_{p})$, then by definition of wreath stabilizers, $g^{B_{p}}$ is trivial, and $g$ fixes $B_{p}'$ setwise. 

Let $B_{q} \in \mathcal B_{q}$ such that $B_{q} \cap B_{p} \neq \emptyset$. Then since $B_{q} \cap B_{p}$ is a point of $B_p$ and therefore is fixed by $g$, $g(B_{q})=B_{q}$, so $g(B_{p}'\cap B_{q})=B_{p}'\cap B_{q}$. Since $g\in \WStab_G(B_{p})$ was arbitrary and $B_{p}'\cap B_{q}$ is a single point, $\WStab_G(B_{p})$ is not transitive on $B_{p}'$. Now by definition of wreath stabilizers,  $\WStab_G(B_{p})$ must be trivial on $B_{p}'$. 

We conclude that $\WStab_G(B_{p})=\WStab_G(B_{p}'),$ so $B_{p} \subset E \in \mathcal E$ implies $B_{p}'\subset E$. Since $B_{p}'$ was an arbitrary element of $\mathcal B_{p}$ in $B_{pq}$, this implies $B_{pq} \subseteq E$. Therefore $\mathcal B_{pq} \preceq \mathcal E$.

(\ref{disappearing1} $\Rightarrow$) Suppose that $\mathcal B_{pq} \preceq \mathcal E$. Thus, for every $B_{p}, B_{p}' \in \mathcal B_{p}$ with $B_{p}, B_{p}' \subset B_{pq} \in \mathcal B_{pq}$, we have $$\WStab_G(B_{p})=\WStab_G(B_{p}').$$ We intend to apply the Switchability Corollary~\ref{switch cor}.

Let $R_1=\langle \rho_1\rangle$, and $R_2=\langle \rho_2\rangle$.
 Let $H=\langle \rho_1^{n/pq},\rho_2^{n/pq}\rangle$, and $g \in \fix_H(\mathcal B_{p})$ have order a power of $p$. Since the order of $g$ is a power of $p$, it must act as a $p$-cycle (or trivially) on each block of $\mathcal B_p$ in $B_{pq}$. Since $\WStab_G(B_{p})=\WStab_G(B_{p}')$ for every $B_p' \subset B_{pq}$, this implies that $g^{B_{pq}} \in \langle \rho_1^{n/p}\rangle^{B_{pq}}$. We conclude that the Sylow $p$-subgroup of $(\fix_H(\mathcal B_{p}))^{B_{pq}}$ is $\langle \rho_1^{n/p}\rangle^{B_{pq}}$, which has order $p$. The hypotheses of the Switchability Corollary are now satisfied, so $\mathcal B_{p}$ and $\mathcal B_{q}$ are switchable.
 
(\ref{disappearing2}) We will prove the contrapositive. 
Fix some arbitrary $B_{pq} \in \mathcal B_{pq}$, and suppose $B_{p} \subset B_{pq}, E$ and $B_{pq}\subseteq F$, where $B_{p} \in \mathcal B_{p}$, $E \in \mathcal E$, and $F\in \mathcal F$.
Suppose that $\mathcal E \not\prec \mathcal F$; we aim to show that $\mathcal B_{pq} \preceq \mathcal E$, and therefore by (\ref{disappearing1}), $\mathcal B_{p}$ and $\mathcal B_{pq}$ are switchable, completing the proof. If $\mathcal E =\mathcal F$ then $\mathcal B_{pq} \preceq \mathcal E$ is immediate. We may therefore assume that $\mathcal E \not\preceq\mathcal F$.

Since $\mathcal E \not\preceq \mathcal F$, by transitivity there must exist $B_{pq}' \in \mathcal B_{pq}$ such that $B_{pq}' \subset F' \in \mathcal F$ with $F\neq F'$, but there is some $B_{p}' \in \mathcal B_{p}$ with $B_{p}'\subset B_{pq}'$ such that $B_{p}' \subset E$.
Therefore $\WStab_G(B_{p}')=\WStab_G(B_{p})$.

Since $F \neq F'$, we have $$\WStab_{G/\mathcal B_p}(B_{pq}/\mathcal B_p)\neq \WStab_{G/\mathcal B_p}(B_{pq}'/\mathcal B_p),$$ so by definition of wreath stabilizers, $\WStab_{G/\mathcal B_p}(B_{pq}'/\mathcal B_p)$ is transitive on $B_{pq}/\mathcal B_p$. Hence for every $B \in \mathcal B_p$ with $B \subset B_{pq}$, there is some $g \in G$ such that $g/\mathcal B_p \in \WStab_{G/\mathcal B_p}(B_{pq}'/\mathcal B_p)$ and $g(B_p)=B$. But then $$g^{-1}\WStab_G(B_p')g=\WStab_G(B_p')=\WStab_G(B_p)=g^{-1}\WStab_G(B)g,$$
and therefore $\WStab_G(B)=\WStab_G(B_p')$. Thus $B \subset E$ for every $B \subset B_{pq}$, implying $B_{pq} \subset E$. Since $B_{pq} \in \mathcal B_{pq}$ was arbitrary, $\mathcal B_{pq} \preceq \mathcal E$; this completes the proof.
\end{proof}

In the general setting, our next result tells us that if $\mathcal B_{kp_i}$ and $\mathcal B_{kp_{i+1}}$ are switchable, then the $\mathcal B_{kp_ip_{i+1}}/\mathcal B_{kp_{i+1}}$-fixer block system refines the $\mathcal B_{kp_i}/\mathcal B_k$-fixer block system. 

\begin{lem}\label{fixers don't grow}
Suppose $G$ is transitive, with block systems $\mathcal B_p, \mathcal B_q\prec\mathcal B_{pq}$. 

Let $\mathcal E, \mathcal F$ be the $\mathcal B_{p}$- and the $\mathcal B_{pq}/\mathcal B_q$-fixer systems of $G$ and $G/\mathcal B_q$. Then $\mathcal E \succeq \mathcal F$.
\end{lem}

\begin{proof}
Let $B_p, B_p' \in \mathcal B_p$ and $B_{pq}, B_{pq}' \in \mathcal B_{pq}$ with $B_p\subset B_{pq}$ and $B_p' \subset B_{pq}'$. 
We assume that $$\WStab_{G/\mathcal B_q}(B_{pq}/\mathcal B_q)=\WStab_{G/\mathcal B_q}(B_{pq}'/\mathcal B_q)$$ and will deduce that $\WStab_G(B_p)=\WStab_G(B_p')$.

Recall that $\WStab_G(B_p)$ is either trivial or transitive on $B_p'$; if it is trivial then since $\WStab_G(B_p)$ and $\WStab_G(B_p')$ are conjugate in $G$, they must be equal and we are done. 

So we may assume that $\WStab_G(B_p)$ is transitive on $B_p'$; this will lead to a contradiction. Since $B_p'$ has $p$ elements and $p$ is prime, there must be an element $g \in \WStab_G(B_p)$ that acts transitively as a $p$-cycle on $B_p'$. 

Notice that each block of $\mathcal B_q$ in $B_{pq}$ has a unique point of intersection with $B_p$, and each block of $\mathcal B_q$ in $B_{pq}'$ has a unique point of intersection with $B_p'$. This implies that $g/\mathcal B_q$ is trivial on $B_{pq}/\mathcal B_q$, and acts transitively as a $p$-cycle on $B_{pq}'/\mathcal B_q$. Since $g$ has order $p$ and any block of $\mathcal B_{pq}/\mathcal B_q$ has size $p$, $g$ must act trivially or transitively on each block of $\mathcal B_{pq}/\mathcal B_q$, so $g/\mathcal B_q \in \WStab_{G/\mathcal B_q}(B_{pq}/\mathcal B_q)$. But this contradicts our choice of $g$, since by hypothesis
$$\WStab_{G/\mathcal B_q}(B_{pq}/\mathcal B_q)=\WStab_{G/\mathcal B_q}(B_{pq}'/\mathcal B_q),$$
meaning $g$ must fix the blocks of $\mathcal B_q$ in $B_{pq}'$. 
\end{proof}

We next show that if our group $G$ is solvable, fully switchable, and normally $m$-step imprimitive, and is generated by two regular cyclic subgroups, then we can actually conclude $\mathcal E=\mathcal F$. This means that in these circumstances, if we can reach one normal $m$-step imprimitivity sequence from another by a sequence of pairwise switches, then the blocks of size $p$ that we get by modding out the next-smallest block system in each of the sequences, give us the same fixer system. 

\begin{lem}\label{fixers don't change}
Let $n$ be almost square-free. 
Let $G=\langle R_1,R_2\rangle$ be solvable and fully switchable, with $R_1$ and $R_2$  cyclic. Suppose  that $G$ admits $\mathcal B_p,\mathcal B_q \prec \mathcal B_{pq}$, and has a normal $m$-step imprimitivity sequence where $m=\Omega(n)$.

Let $\mathcal E, \mathcal F$ be the $\mathcal B_{p}$- and the $\mathcal B_{pq}/\mathcal B_q$-fixer systems of $G$. Then $\mathcal E = \mathcal F$.
\end{lem}

\begin{proof}
That $\mathcal F \preceq \mathcal E$ is given in Lemma~\ref{fixers don't grow}. We must show that $\mathcal E \preceq \mathcal F$. Let $B_p, B_p' \in \mathcal B_p$ and $B_{pq}, B_{pq}' \in \mathcal B_{pq}$ with $B_p\subset B_{pq}$ and $B_p' \subset B_{pq}'$, and assume $B_p, B_p' \subset E$ for some $E \in \mathcal E$. Since $\mathcal B_{pq} \preceq \mathcal F \preceq \mathcal E$, $pq \mid |E|$. Let $\ell$ be such that $|E|=\ell pq$. We need to show that there is some $F \in \mathcal F$ such that $B_{pq},B_{pq}' \subset F$; that is, that $$\WStab_{G/\mathcal B_q}(B_{pq}/\mathcal B_q)=\WStab_{G/\mathcal B_q}(B_{pq}'/\mathcal B_q).$$

Suppose that $G$ admits a block system $\mathcal B_{q\ell}$ with blocks of size $q\ell$. Any element $g\in \WStab_{G/\mathcal B_q}(B_{pq}/\mathcal B_q)$ must fix $E$ setwise since $\mathcal B_{pq} \preceq \mathcal E$, and must fix $B_{pq}'$ setwise. Also, $g$ must fix each block of $\mathcal B_q$ in $B_{pq}$. Since each block of $\mathcal B_{q\ell}$ in $E$ intersects $B_{pq}$ in a unique block of $\mathcal B_q$, this implies that each block of $\mathcal B_{q\ell}$ in $E$ is fixed setwise by $g$, so its intersection with $B_{pq}'$ (this intersection is a block of $\mathcal B_q$) is fixed setwise by $g$. Thus each block of $\mathcal B_q$ in $B_{pq}'$ is fixed by $g$, so $g$ is also an element of $\WStab_{G/\mathcal B_q}(B_{pq}'/\mathcal B_q)$; this completes the proof. So our goal in the rest of this proof is to show that $G$ admits a block system with blocks of size $q\ell$.

Let $\rho_1, \rho_2$ be generators for $R_1$ and $R_2$ respectively, and for each divisor $k$ of $n$ let $\sigma_k=\rho_1^{n/k}$ and $\tau_k=\rho_2^{n/k}$ (which have order $k$). By Lemma~\ref{p central}, $\sigma_p$ is central in $\langle \sigma_{\ell pq},\tau_{\ell pq}\rangle$.

Let $\ell=r_1\cdots r_s$ where each $r_i$ is prime and $G$ has a block system $\mathcal R_i$ with blocks of size $pqr_1\cdots r_i$ for each $1 \le i \le s$. Such an ordering for the prime divisors of $\ell$ exists (see Lemma~\ref{sequence with system}). Take $r_0=1$. We show inductively that $G$ admits blocks of size $qr_0\cdots r_i$ for every $0 \le i \le s$. The base case of $i=0$ is true by hypothesis. Suppose that $G$ admits a block system $\mathcal C_j$ with blocks of size $qr_0 \cdots r_j$ for some $0 \le j \le s-1$. Consider the action of $G$ on the blocks of $\mathcal C_j$ in some block of $\mathcal R_{j+1}$; notice that there are $pr_{j+1}$ such blocks. 

 Note that since $r_{j+1}\mid \ell$, we have $\sigma_{pr_{j+1}},\tau_{pr_{j+1}} \in \langle \sigma_{\ell pq},\tau_{\ell pq}\rangle$. Thus $\sigma_{p}$ is central in $\langle \sigma_{pr_{j+1}},\tau_{pr_{j+1}}\rangle$. It is therefore clear that for every $D \in \mathcal R_{j+1}/\mathcal C_j$, we have $(\langle \sigma_p\rangle /\mathcal C_j)^D$ is central in $(\langle \sigma_{pr_{j+1}},\tau_{pr_{j+1}}\rangle/\mathcal C_j)^D$, and the hypotheses of the Switchability Corollary~\ref{switch cor} are satisfied. Therefore $p$ and $r_{j+1}$ are switchable, so $G/\mathcal C_j$ admits blocks of size $r_{j+1}$. Thus $G$ admits blocks of size $|C_j|r_{j+1}$. This completes our induction and the proof. 
\end{proof}

The final result we present in this section gives us information about how fixer systems interact in the presence of a normal $m$-step imprimitivity sequence.

\begin{lem}\label{composite wreath stabilizers}
Let $R \le G$, where $R$ is cyclic. Suppose that $G$ is solvable, $5/2$-closed, and admits a normal $m$-step imprimitivity sequence, where $m=\Omega(n)$.

Suppose $G$ also admits normal block systems $\mathcal B_{p_1},\ldots, \mathcal B_{p_s}$, and let $\mathcal E_{p_i}$ be the $\mathcal B_{p_i}$-fixer system for each $1 \le i \le s$. Then taking  $\mathcal E_{n_s}$ to be the $\mathcal B_{n_s}$-fixer system, for every $1 \le i \le s$ we have $\mathcal B_{n_s} \preceq \mathcal E_{p_i}$.

Also, if $\mathcal E$ is a block system of $G$ such that for each $i$,  $\mathcal E_{p_i}\preceq \mathcal E$, then  $\mathcal E_{n_s} \preceq \mathcal E$.
\end{lem}

\begin{proof}
Since $G$ admits $\mathcal B_{p_1}, \ldots, \mathcal B_{p_s}$, by Lemma~\ref{normal intersections} it also admits $\mathcal B_{k}$ for every divisor $k$ of $n_s$. Observe that for any $p_i$, the $\mathcal B_{n_s}/\mathcal B_{n_s/p_i}$-fixer system is certainly refined by the blocks of $\mathcal B_{n_s}$. Therefore Lemma~\ref{fixers don't grow} tells us that $\mathcal B_{n_s} \preceq \mathcal E_{p_i}$, proving the first conclusion.

For any given $1 \le i \le s$, let $E \in \mathcal E_{p_i}$. 
Since $G$ is solvable, so is $\fix_G(\mathcal B_{p_i})$, so by the definition of $5/2$-closed, if $R=\langle \rho\rangle$ then  $\rho^{n/p_i}\vert_E \in G$. Since $p_i$ was arbitrary, this is true for every $1 \le i \le s$.

Let $B, B' \in \mathcal B_{n_s}$ and suppose $B$ and $B'$ are in different blocks of $\mathcal E$. 
Let $E$ and $E'$ be the blocks of $\mathcal E$ that contain $B$ and $B'$ (respectively). Define $H$ to be the subgroup of $G$ generated by $$\left\langle \prod_{E_i' \in \mathcal E_{p_i}, E_i' \subset E'} \rho^{n/p_i}\vert_{E_i'} : 1 \le i \le s\right\rangle=\langle \rho^{n/p_i}\vert_{E'}: 1 \le i \le s\rangle.$$
Note that $H \le \fix_G(\mathcal B_{n_s})$, and $H$ fixes $B$ (in fact all of $E$) pointwise. Furthermore, if $B'' \in \mathcal B_{n_s}$ then either $B'' \not \subseteq E'$, in which case $H$ is trivial on $B''$, or $B'' \subseteq E'$, in which case the generators of $H$ as listed generate a transitive action on $B''$.  Therefore $H$ is either trivial or transitive on each block of $\mathcal B_{n_s}$, so $H \le \WStab_G(B)$.
This shows that $\WStab_G(B)\neq \WStab_G(B')$, and therefore $B$ and $B'$ are in different blocks of $\mathcal E_{n_s}$, completing the proof.
\end{proof}

\section{Main theorems}

In this final section of our paper, we will be presenting and proving a number of results that can be applied to show that various families of groups have the DCI property. Each of our results requires the hypotheses that the group containing our regular subgroups is solvable and fully switchable; we have shown earlier in this paper that in the situations we are interested in, these hypotheses can be achieved by conjugation within the group we start with. We also require that our group has a normal $m$-step imprimitivity sequence. We will rely on work from other papers to tell us when this can be done. We begin by providing the theorem we will be relying on for this aspect of our proofs. The following statement is not identical to the statement in~\cite{DobsonMMS2026preprint}. Since the translation is not at all transparent, we provide some details. First, we omit the families of groups they include whose Sylow $2$-subgroups are $C_2^3$ or $C_2^4$ so do not have cyclic subgroups of index $2$, since these do not fit with our proofs. In their work, this leaves groups of the forms:
\begin{itemize}
\item $C_m \times R_2$ where $R_2 \in \{1, C_2, C_2^2, C_4, Q_8\}$ and $m$ is odd, or
\item $C_m \rtimes \langle y \rangle$ with $o(y) \in \{2,4,8\}$, and $y^2$ but not $y$ is in the centre of $R$.
\end{itemize}
They also require that the order of the automorphism group of the Sylow $2$-subgroup be coprime to the order of $m$; within the groups listed above this means that if the Sylow $2$-subgroup is $C_2^2$ or $Q_8$ then $3 \nmid m$. Finally, they list some exceptional situations that may arise if there is a quotient group of the form $C_3 \rtimes \langle y \rangle$ with $o(y) \in 4, 8$. We ignore all such groups in order to avoid the exceptional situations. The result below lists the groups that remain.

By $\textrm{Dic}(m)$ we mean the dicyclic group of order $4m$: that is, $\langle a,x: a^{2m}=1,x^2=a^m, x^{-1}ax=a^{-1}\rangle$. When $m$ is even these are generalised quaternion groups whose Sylow $2$-subgroups are isomorphic to $Q_8$, while when $m$ is odd the Sylow $2$-subgroups are isomorphic to $C_4$. 

\begin{thrm}[\cite{DobsonMMS2026preprint}, Corollary 5.6]\label{dihedral m-step}
Let $k$ be square-free (but possibly even). Let $R_1$ be a regular group that lies in any of the following families:
\begin{enumerate}
\item $C_k$ or $C_{2k}$;
\item $C_k \times C_2$, where $6 \nmid k$;
\item $D_{k_1} \times C_{k_2}$ where $k_1$ is the order of the dihedral group and $k_1k_2=k$;
\item $D_{k_1} \times C_{2k_2}$ where $k_1$ is the order of the dihedral group, $k_1k_2=k$, and $3 \nmid k$;
\item $\textrm{Dic}(k_1)\times C_{k_2}$ where $k_1$ is even, $k_1k_2=k$, and $3 \nmid k$ (note that when $k_1=2$ this is $C_{k_2} \times Q_8$, so we do not have to list this separately);
\item $\textrm{Dic}(k_1)\times C_{k_2}$ where $k_1k_2=k$ is odd, and $3 \nmid k_1$;
\item $C_k \rtimes \langle y \rangle$ with $3 \nmid k$, $k$ odd, $o(y)=8$, and $y^2$ but not $y$ in the centre of the group.
\end{enumerate}
Let $R_2$ be a regular group isomorphic to $R_1$, of degree $n$. Then there is some $g \in \langle R_1, R_2\rangle$ such that $\langle R_1, g^{-1}R_2g\rangle$ is normally $\Omega(n)$-step imprimitive; furthermore, the sequence $p_1, \ldots, p_{\Omega(n)}$ of ratios between the sizes of blocks in successive block systems in this sequence, is non-increasing, so $p_{\Omega(n)}=2$.
\end{thrm}

The last of these families will not succumb completely to the strategies we employ in this paper, but we include it because several of the results we prove in this section do apply to it.

Our first main result effectively shows that cyclic groups of almost square-free order have the DCI property (which was already known) and that the conjugation required can be achieved in the $5/2$-closure (which was not). This can be seen by taking $H_1=\langle \rho_1\rangle$ in the statement, applying Theorem~\ref{dihedral m-step} to achieve normal $m$-step imprimitivity, Lemma~\ref{solvable} to reduce to a solvable group and Lemma~\ref{switched lemma} to a group that is fully switchable. Then observe that the result implies that we can continue to find conjugates for $R_2$ in $G^{(5/2)}$ that admit more and more blocks until the conditions of the statement fail because the conjugate has reached $\langle \rho_1\rangle$. Allowing $H_1$ to contain a cyclic subgroup rather than necessarily being cyclic will enable us to apply this result as a step in showing that other families of groups have the DCI property.

\begin{thrm}\label{cyclic done}
Let $n$ be almost square-free, and $G=\langle H_1, R_2\rangle$ of degree $n$ solvable and fully switchable with a normal $m$-step imprimitivity sequence where $m=\Omega(n)$. Let $\langle \rho_1 \rangle \le H_1$ and $R_2=\langle \rho_2\rangle$ be regular cyclic groups. Assume that $R_2 \neq \langle \rho_1\rangle$.

Then we can find coprime divisors $\ell$ and $r$ of $n$, with $r$  prime, and a $g \in G^{(5/2)}$ such that:
\begin{enumerate}
\item $G$ admits $\mathcal B_{\ell}$ and $\mathcal B_{\ell r}$;\label{cyclic done 1}
\item $g$ fixes every block of $\mathcal B_\ell$;\label{cyclic done 2}
\item if $\mathcal F_{\ell}$ is the $\mathcal B_{\ell}$-fixer system for $G$, then for each $F \in \mathcal F_{\ell}$, there is some $j$ and some $j_F$ such that $g\vert_{F}=\rho_2^{-jn/r}\rho_1^{jj_Fn/r}\vert_F$; and \label{cyclic done 3}
\item $\langle \rho_1, g^{-1}R_2g\rangle$ admits blocks that $\langle \rho_1,R_2\rangle$ does not.\label{cyclic done 4}
\end{enumerate}
\end{thrm}

\begin{proof}
We begin the proof by establishing some notation, and choosing the appropriate $\ell$ and $r$.

Let $G_1=\langle \rho_1, R_2\rangle$.
Choose $\mathcal C$ to be a block system for $G$ whose blocks have size $k$, chosen to be maximal subject to the condition that if $p, q \mid k$ then $p$ and $q$ are switchable. Note that this implies that $G$ admits a block system $\mathcal B_{k'}$ with blocks of size $k'$ for every divisor $k'$ of $k$. If $k=n$ then since $G$ is solvable, by Lemma~\ref{solvable blocks} $G$ has a unique regular cyclic subgroup. Thus $R_2=\langle \rho_1\rangle$, contradicting one of our hypotheses. We may therefore assume $k<n$.

By Lemma~\ref{sequence with system}, $G$ admits a normal $m$-step imprimitivity sequence that includes $\mathcal C$.
Since $k<n$, there must be some prime $r$ with $r\mid n$ such that $G$ admits a block system $\mathcal D$ with blocks of size $kr$. By our choice of $\mathcal C$ as maximal, there is some prime $p \mid k$ such that $p$ is not switchable with $r$. Since $G$ admits each $\mathcal B_{k'}$ where $k' \mid k$, we may choose the normal $m$-step imprimitivity sequence to begin with $\mathcal B_p$.
 Note that this is also a normal $m$-step imprimitivity sequence for $G_1$. (The normality of any block system is immediate from the presence of regular cyclic subgroups in $G$, $G_1$, and $R_2$.) Fix this sequence.

Partition the prime divisors of $k$ into two sets: $\{q_1, \ldots, q_a\}$ are the primes that are switchable with $r$, while $\{p=r_1, \ldots, r_b\}$ are the primes that are not switchable with $r$. Let $k_1$ be the product of the $q_i$s and $\ell$ the product of the $r_i$s. Note that since $G$ admits $\mathcal B_{\ell}$ and each $q_i$ is switchable with $r$, $G$ also admits $\mathcal B_{\ell r}$. We now have conclusion~\eqref{cyclic done 1}.

Our goal for the next portion of this proof will be to define $g$. In order to do this, we will be using a number of block systems of $G_1$ that we still need to define and establish. To help the reader follow the technical details that follow, we take a moment to explain what we are trying to achieve, and how. We will define a block system $\mathcal E$ and show that $\mathcal C, \mathcal F_\ell \preceq \mathcal E$. We will also define $\mathcal F$, where each block of $\mathcal F$ is an orbit of blocks of $\mathcal E$ under $\rho_1^{n/r}$. Then we will define a collection of maps $\beta_{j,F}=\rho_2^{-jn/r}\rho_1^{jj_Fn/r}$ where $0 \le j \le r-1$, and $j_F$ is a constant that depends on $F \in \mathcal F$. We will choose the constants $j_F$ so as to ensure that for every $0 \le j \le r-1$, $\beta_{j,F}$ fixes every block of $\mathcal C$ in $F$, and every block of $\mathcal B_\ell$ in $F$ (recall that $\mathcal C, \mathcal F_\ell \preceq \mathcal E \prec \mathcal F$, and that $\mathcal B_{\ell} \preceq \mathcal F_\ell$). Finally, we will define $g$ so that on any block $E \in \mathcal E$ with $E \subset F$, $g$ acts as $\beta_{j,F}$ for some $j$. Before delving into the details, we explain why this strategy leads to conclusions~\eqref{cyclic done 2} and~\eqref{cyclic done 3}. Conclusion~\eqref{cyclic done 2} follows from the definition of $g$ combined with the fact that each $\beta_{j,F}$ fixes each block of $\mathcal B_\ell$ in $F$. Combining the definition of each $\beta_{j, F}$ with what we have explained about the definition of $g$, and the fact that $\mathcal F_\ell \preceq \mathcal E$ yields conclusion~\eqref{cyclic done 3}. 

We now define $\mathcal E$.
For each $\mathcal B_{n_i}$ in our fixed normal $m$-step imprimitivity sequence, let $\mathcal E_{p_i}$ be the $\mathcal B_{n_i}/\mathcal B_{n_{i-1}}$-fixer system for $G_1/\mathcal B_{n_{i-1}}$. Note that we switch from considering $G$ to $G_1$ at this point; this will enable us later to apply Lemma~\ref{disappearing} to the fixer systems. We define $\mathcal E$ to be the block system for $G_1$ with the smallest possible blocks such that $\mathcal E \succeq \mathcal E_{r_i}$ for each $1 \le i \le b$. 

Using Lemmas~\ref{fixers don't change} and~\ref{composite wreath stabilizers}, we see that since $\ell$ is the product of the $r_i$s, $\mathcal E_\ell \preceq \mathcal E$, where $\mathcal E_\ell$ is the $G_1$-fixer system for $\mathcal B_\ell$. Since $G_1 \le G$, if $B \in \mathcal B_{\ell}$ then $\WStab_{G_1}(B) \le \WStab_G(B)$. This implies that if the $\mathcal B_{\ell}$-fixer system for $G$ is $\mathcal F_{\ell}$, then $\mathcal F_{\ell} \preceq \mathcal E_{\ell}$. Therefore $\mathcal F_\ell \preceq \mathcal E$, as claimed.

Now we show that $\mathcal C \preceq \mathcal E$.
Let $q$ be an arbitrary prime divisor of $k$. Since $k/q$ is a divisor of $k$, both $G$ and $G_1$ admit $\mathcal B_{k/q}$. Therefore there is a $\mathcal C/\mathcal B_{k/q}$-fixer system for $G_1/\mathcal B_{k/q}$. By our definition of such a fixer system, this system is refined by $\mathcal C$ (this includes the possibility that they are equal). By Lemma~\ref{fixers don't grow}, this implies $\mathcal E_q \succeq \mathcal C$. In particular, this means $\mathcal E \succeq \mathcal C$. However, as we will show next, $\mathcal E \prec \mathcal E_r$, and $r$ is not a divisor of the size of the blocks of $\mathcal E$. This will enable us to define $\mathcal F$.

Let $1 \le i \le a$ and $1 \le j \le b$. Applying Lemma~\ref{disappearing}(1) to $q_i$ or to $r_j$, and using Lemma~\ref{fixers don't change}, we conclude that $\mathcal B_{q_ir} \preceq E_{q_i}$ and $\mathcal B_{r_jr} \not\preceq \mathcal E_{r_i}$. Accordingly, since $\mathcal C \preceq \mathcal E_q$ for both $q=q_i$ or $q=r_j$, we must have $\mathcal D \preceq \mathcal E_{q_i}$ and $\mathcal D \not\preceq \mathcal E_{r_j}$. Furthermore, by Lemma~\ref{disappearing}(2), $\mathcal E_{r_j} \prec \mathcal E_r$.
Notice that since $\mathcal C \preceq \mathcal E_{r_i}$ but $\mathcal D \not \preceq \mathcal E_{r_i}$, the sizes of the blocks of $\mathcal E_{r_i}$ are not divisible by $r$. By Lemma~\ref{normal intersections}, the size of the blocks of $\mathcal E$ is the least common multiple of the sizes of the blocks of each $\mathcal E_{r_i}$. In particular, this is not a multiple of $r$. We now have $\mathcal E \prec \mathcal E_r$.

Let $s$ be the size of the blocks of $\mathcal E$, and let $\mathcal F$ be the block system of $G_1$ that has blocks of size $sr$ (this exists since $sr$ is the least common multiple of the sizes of the blocks of $\mathcal E$ and the blocks of $\mathcal D$, see Lemma~\ref{normal intersections}). Observe that since $\mathcal E \prec \mathcal E_r$ and $r$ is a divisor of the size of the blocks of $\mathcal E_r$, we must have $\mathcal F \preceq \mathcal E_r$.

The next step in our proof will be to define the family of maps $\beta_{j,F}$. In particular, we need to choose values for the constants $j_F$ that ensure that $\beta_{j,F}$ fixes each block of $\mathcal C$ and each block of $\mathcal B_\ell$ in $F$.

Fix some $C \in \mathcal C$, and let $D \in \mathcal D$ be such that $C \subset D$. Lemma~\ref{solvable blocks} tells us that since $G_1$ is solvable, $(\fix_{G_1/\mathcal C}(\mathcal D/\mathcal C))^{D/\mathcal C}$ has a unique regular cyclic subgroup (this group is actually a subgroup of $\AGL(1,r)$). There is therefore some $j_C$ such that $\rho_2^{n/r}(C)=\rho_1^{j_Cn/r}(C)$. By the same logic, $\beta_{1,C}=\rho_2^{-n/r}\rho_1^{j_Cn/r}$ must in fact fix every block of $\mathcal C$ in $D$. The same is true for each $\beta_{j,C}=\rho_2^{-jn/r}\rho_1^{jj_Cn/r}$, for $1 \le j \le r-1$. Given any $j$ with $1 \le j \le r-1$,  $\beta_{j,C}$ lies in $\fix_G(\mathcal D)$ and its action is trivial or transitive on the blocks of $\mathcal C$ in any block of $\mathcal D$. Therefore  $\beta_{j,C} \in \WStab_{G_1/\mathcal C}(D/\mathcal C)$. By definition of $\mathcal E_r$, $\beta_{j,C}$ must fix every block of $\mathcal C$ in the block of $\mathcal E_r$ that contains $C$. In particular, since $\mathcal F \preceq \mathcal E_r$, $\beta_{j,C}$ fixes every block of $\mathcal C$ in $F$, where $C \subset F \in \mathcal F$. This implies that $j_C$ and $\beta_{j,C}$ depend only on $F$ rather than on $C$, so we will use $j_F$ to denote $j_C$ and $\beta_{j,F}$ to denote $\beta_{j,C}$. We have now established that $\beta_{j,F}$ fixes each block of $\mathcal C$ in $F$.

Now we show that $\beta_{j,F}$ fixes every block of $\mathcal B_\ell$ in $F$. 
Consider any $q_i$, $1 \le i \le a$. Since $r$ and $q_i$ are switchable, $G_1$ admits a block system  $\mathcal B_{kr/q_i}$; in particular, $D$ consists of $q_i$ blocks of $\mathcal B_{kr/q_i}$, so $F$ is also a union of blocks of $\mathcal B_{kr/q_i}$. Since $R_2$ admits $\mathcal B_{kr/q_i}$, its blocks must be the orbits of $\rho_2^{nq_i/(kr)}$. Since $\rho_2^{n/r} \in \langle \rho_2^{nq_i/(kr)}\rangle$, the action of $\rho_2^{n/r}$ must fix these blocks. Since the same is true for $\rho_1^{n/r}$, we see that $\beta_{j,F} \in \fix_{G_1}(\mathcal B_{kr/q_i})$. We showed above that $\beta_{j,F}$ also fixes each block of $\mathcal C$ in $F$, so $\beta_{j,F}$ must fix each intersection of a block of $\mathcal C$ with a block of $\mathcal B_{kr/q_i}$ in $F$. Taking the intersection over all the $q_i$s, and noting that $k/k_1=\ell$, we see that $\beta_{j,F}$ must fix each block of $\mathcal B_{\ell}$ in $F$. 

To complete the proofs of conclusions~\eqref{cyclic done 2} and~\eqref{cyclic done 3}, it only remains to define $g$ along the lines we have said we will, as a product of various $\beta_{j,F}\vert_E$s, where $E \in \mathcal E$ with $E \subset F$.  Choose one block of $\mathcal E$ in each block of $\mathcal F$, and label these blocks as $E'_1, \ldots E'_{n/rs}$, with $E_i \subset F_i \in \mathcal F$.

Define
$$g=\prod_{1 \le i \le n/rs}\prod_{0 \le j \le r-1} \beta_{j,F_i}\vert_{\rho_2^{-jn/r}(E_i')}.$$

We now move to showing the final conclusion, that $G_2=\langle \rho_1,g^{-1}R_2g\rangle$ admits a block system that $G_1$ did not. 
Letting $tp$ be the size of the blocks of $\mathcal E_p$, we will show that $G_2$ admits blocks of size $rt$, and $G_1$ does not.

The group $\langle \rho_1\rangle$ admits a unique block system $\mathcal B_{rt}$, consisting of the orbits of $\langle \rho_1^{n/rt}\rangle$. So if either $G_1$ or $G_2$ admits a block system with blocks of size $rt$, it will be $\mathcal B_{rt}$. 

By definition of $\mathcal E_p$, the Sylow $p$-subgroup of $\fix_{G_1}(\mathcal B_p)$ has order $p$ on any block of $\mathcal E_p$, but the Sylow $p$-subgroup of $\fix_{G_1}(\mathcal B_p)$ has order $p^2$ on any two distinct blocks of $\mathcal E_p$. We noted earlier in this proof that the size of the blocks of any $\mathcal E_{r_i}$ is not divisible by $r$; this implies that there is an element of the Sylow $p$-subgroup of $\fix_{G_1}(\mathcal B_p)$ that fixes an orbit of $\langle \rho_1^{n/t}\rangle$ pointwise, but moves the image of that orbit under $\rho_1^{n/r}$ to its image under $\rho_1^{n/r+n/p}$. Since $\rho_1^{n/p} \notin \langle \rho_1^{n/rt}\rangle$, this shows that $\mathcal B_{rt}$ is not admitted by $G_1$.

Using an argument we have seen before that arises from the definition of $\mathcal E_p$, each prime divisor of $t$ is switchable with $p$, so $G_1$ admits a block system $\mathcal B_t$. Observing that $g \in G_1^{(5/2)}$, Theorem~\ref{same blocks} implies that so does $G_2$. 
Since $R_1$ admits $\mathcal B_{rt}$, to show that $G_2$ admits $\mathcal B_{rt}$ we need only show that the orbits of $g^{-1}\rho_2^{n/r}g$ are the blocks of $\mathcal B_{rt}$, since this will imply that the unique block system of $g^{-1}R_2g$ that has blocks of size $rt$ is the same as that for $R_1$. Since $G_1$ and therefore $G_2$ admits $\mathcal B_t$, it suffices to show that $g^{-1}\rho_2^{n/r}g$ maps any block of $\mathcal B_t$ to a block of $\mathcal B_t$ in the same orbit of $\langle \rho_1^{n/r}\rangle$.

Let $B \in \mathcal B_t$. Note that $\mathcal B_t \prec \mathcal E_p \prec \mathcal E$. We will perform a calculation to show that $g^{-1}\rho_2^{n/r}g(B)=\rho_1^{n/r}(B)$. To perform the calculation, we need to know which block of $\mathcal E$ contains $B$. Let $i_1, j_1$ be such that $B \subset \rho_1^{(-j_1)j_{F_{i_1}}n/r}(E_{i_1}')$. Let $B_1 \subset E_{i_1}'$ be such that $B=\rho_1^{(-j_1)j_{F_{i_1}}n/r}(B_1)$. Observe that by the choice of $j_{F_{i_1}}$ to ensure that $\beta_{j,F}$ fixes every block of $\mathcal C$ contained in $F_{i_1}$, and since $\mathcal C \preceq \mathcal E$, we have $\rho_1^{-j_1j_{F_{i_1}}n/r}(E_{i_1}')=\rho_2^{-j_1n/r}(E_{i_1}')$. Thus there is some $B_1' \in \mathcal B_t$ such that $B_1' \subset E_{i_1}'$ and $\rho_1^{-j_1j_{F_{i_1}}n/r}(B_1)=\rho_2^{-j_1n/r}(B_1')$.
Now
\begin{align*}
g^{-1}\rho_2^{n/r}g(B) &= g^{-1}\rho_2^{n/r}g\rho_1^{-j_1j_{F_{i_1}}n/r}(B_1)\\
&=g^{-1}\rho_2^{n/r}g\rho_2^{-j_1n/r}(B_1')\\
&=g^{-1}\rho_2^{n/r}\beta_{j_1,F_{i_1}}\rho_2^{-j_1n/r}(B_1')\\
&=g^{-1}\rho_2^{n/r}\beta_{j_1,F_{i_1}}\rho_1^{-j_1j_{F_{i_1}}n/r}(B_1)\\
&=g^{-1}\rho_2^{n/r}\rho_2^{-j_1n/r}\rho_1^{j_1j_{F_{i_1}}n/r}\rho_1^{-j_1j_{F_{i_1}}n/r}(B_1)\\
&=g^{-1}\rho_2^{(-j_1+1)n/r}(B_1)\\
&=\beta_{j_1-1,F_{i_1}}^{-1}\rho_2^{(-j_1+1)n/r}(B_1)\\
&=\rho_1^{(1-j_1)j_{F_{i_1}}n/r}\rho_2^{(j_1-1)n/r}\rho_2^{(-j_1+1)n/r}(B_1)\\
&=\rho_1^{(1-j_1)j_{F_{i_1}}n/r}(B_1)\\
&=\rho_1^{n/r}(B),
\end{align*}
as claimed. Therefore $G_2$ admits $\mathcal B_{rt}$.
\end{proof}

If we are going to prove that dihedral groups (for example) have the DCI property, we will begin with a group $H$ generated by two regular dihedral subgroups. Suppose we can show that the semiregular cyclic subgroups of $H$ whose orders are half those of the regular dihedral subgroups have the same orbits, so that $H$ admits a block system with two blocks. We want to be able to apply the previous theorem to some $G \le H$, so $G$ must have the form $\langle H_1, R_2\rangle$, where the action of $R_2$ is regular and cyclic on each of the two blocks, and $H_1$ has a subgroup $R_1$ whose action is also regular and cyclic on each of the two blocks. In order for such an application to be useful to us, though, we need to understand the relationship between blocks of $H$ and blocks of $G$. This is the point of our next result, where $H_1=\langle S_1, \tau_1^{-1}\tau_2\rangle$, and $R_2=S_2$.

\begin{lem}\label{dihedral blocks}
Let $n$ be almost square-free, and let $R_1\cong R_2$ be transitive permutation groups of degree $2n$ that have semiregular cyclic subgroups $S_1$ and $S_2$ (respectively) of index $2$. For $i =1,2$, let $\tau_i \in R_i\setminus S_i$. Let $H=\langle R_1, R_2\rangle$, and suppose that $H$ admits a block system $\mathcal B_n$ with $2$ blocks of size $n$. Let $G=\langle S_1, S_2, \tau_1^{-1}\tau_2\rangle$.

Then for $C \in \mathcal B_n$, a set $B \subseteq C$ is a block of $G^C$ if and only if it is a block of $H$.
\end{lem}

\begin{proof}
Suppose $B \subseteq C$ is a block of $H$. Then it is a block of $\fix_H(\mathcal B_n)^C$, and therefore of $G^C \le \fix_H(\mathcal B_n)^C$.

Now suppose $B \subseteq C$ is a block of $G^C$. For $i =1,2$, let $S_i=\langle \rho_i\rangle$. If $|B|=t$, then since $B$ is a block of $S_i^C$, it must be an orbit of $\langle \rho_i^{n/t}\rangle$. Define $\mathcal B=\{r_1(B):r_1 \in R_1\}$, which is the set of orbits of $\langle \rho_1^{n/t}\rangle$. Since $\langle \rho_1^{n/t}\rangle$ is characteristic in $S_1$, it is normal in $R_1$, so $R_1$ admits $\mathcal B$. We will show $\mathcal B$ is also equal to $\{r_2(B):r_2 \in R_2\}$, which is the set of orbits of $\langle \rho_2^{n/t}\rangle$; this implies $R_2$ admits $\mathcal B$ and completes the proof. We already know that $\{r_2(B):r_2 \in S_2\}=\{r_1(B):r_1\in S_1\}$. It remains to show that $\{r_2(B): r_2 \in \tau_2S_2\}=\{r_1(B):r_1 \in \tau_1S_1\}$.

Choose any $x \in B$, an element of the underlying set $\Omega$, and for any $b$, let $a_b$ be such that $\tau_1^{-1}\tau_2\rho_2^b(x)=\rho_1^{a_b}(x)$. Since $B$ is a block of $G^C$, we have $\tau_1^{-1}\tau_2\rho_2^b(B)=\rho_1^{a_b}(B)$. Therefore $\tau_2\rho_2^b(B)=\tau_1\rho_1^{a_b}(B) \in \mathcal B$. This gives $\{r_2(B): r_2 \in \tau_2S_2\}=\{r_1(B):r_1 \in \tau_1S_1\}$, as desired.
\end{proof}

In our next theorem, we use the previous results to show that under modest conditions that will be satisfied for the families of groups that we are studying, when $H =\langle R_1, R_2 \rangle$, then the semiregular cyclic subgroups of $R_1$ and $R_2$ are conjugate in the $5/2$-closure of $H$.

\begin{thrm}\label{2 blocks done-ish}
Let $n \in \{k,2k\}$ where $k$ is square-free (but may be even).

Let $R_1 \cong R_2'$ be transitive permutation groups of degree $2n$ containing semiregular cyclic subgroups of index $2$, $S_1$ and $S_2$ respectively. Suppose that $H=\langle R_1,R_2'\rangle$ has a normal $(\Omega(n)+1)$-step imprimitivity sequence, ending with a block system $\mathcal B_n$ with $2$ blocks of size $n$.  Then there is some $\delta \in H^{(5/2)}$ such that $\delta^{-1}S_2\delta=S_1$.
\end{thrm}

\begin{proof}
Choose $G_0 \le H$ to be a minimal subgroup of $H$ that contains both $R_1$ and some $h^{-1}R_2'h$, where $h \in H$ (so we may assume $G_0=\langle R_1, h^{-1}R_2'h\rangle$). By Corollary~\ref{switched cor}, the minimality of $G_0$ means that it must be fully switchable.

Since $G_0$ is normally $(m+1)$-step imprimitive and minimal, $G_0$ is solvable by Lemma~\ref{solvable}.

Let $\tau_1\in R_1 \setminus S_1$, and $\tau_2 \in h^{-1}R_2'h\setminus h^{-1}S_2h$. Let $B_n=\{C,C'\}$. In Theorem~\ref{cyclic done}, let $H_1=\langle S_1,\tau_1^{-1}\tau_2\rangle^C$, and let $R_2=(h^{-1}S_2h)^C$.  Since $G_0$ is solvable, so is $\langle H_1,R_2\rangle \le \fix_{G_0}(\mathcal B_n)^C$. By Lemma~\ref{dihedral blocks}, subsets of $C$ are blocks of $\langle H_1,R_2\rangle$ if and only if they are blocks of $G_0$. Therefore the normal $(m+1)$-step imprimitivity sequence for $G_0$ gives us a normal $m$-step imprimitivity sequence for $\langle H_1, R_2\rangle$. Lemma~\ref{dihedral blocks} also gives us that $\langle H_1,R_2\rangle$ is fully switchable, since $G_0$ is. So the hypotheses of Theorem~\ref{cyclic done} are all satisfied.

If $S_2^C=S_1^C$, then we switch our attention to $C'$ and apply Theorem~\ref{cyclic done} there instead. Since $C$ was chosen arbitrarily, we can do this. If $S_1^C=(h^{-1}S_2h)^C$ and $S_1^{C'}=(h^{-1}S_2h)^{C'}$ then the proof is complete.

The remaining possibility is that we can find coprime divisors $\ell$ and $r$ of $n$, with $r$ prime, and a $g \in \langle H_1,R_2\rangle^{(5/2)}$ such that $\langle H_1,R_2\rangle$ admits $\mathcal B_\ell$ and $\mathcal B_{\ell r}$; $g$ fixes every block of $\mathcal B_\ell$; if $\mathcal F_\ell$ is the $\mathcal B_\ell$-fixer system for $\langle H_1,R_2\rangle$ and $F \in \mathcal F_\ell$, then there is some $j$ and some $j_F$ such that $g\vert_F=\rho_2^{-jn/r}\rho_1^{jj_Fn/r}\vert_F$; and $\langle \rho_1, g^{-1}\rho_2 g\rangle^C$ admits blocks that $\langle \rho_1,\rho_2\rangle^C$ did not.

By Lemma~\ref{dihedral blocks}, $\mathcal B_\ell$ and $\mathcal B_{\ell r}$ are block systems for $G_0$. Since $\langle H_1, R_2\rangle \le \fix_{G_0}(\mathcal B_n)^C$, for $B \in \mathcal B_\ell$ we have $\WStab_{\langle H_1, R_2\rangle}(B)\le\WStab_{\fix_{G_0}(\mathcal B_n)^C}(B)$, so the intersection of blocks of the $\mathcal B_\ell$-fixer system of $G_0$ with $C$ refines  $\mathcal F_\ell$. If the $\mathcal B_\ell$-fixer system of $G_0$ refines $\mathcal B_n$ then we take $\tau=\tau_1$. Otherwise, let $E$ be a block of the $\mathcal B_\ell$-fixer system of $G_0$. Since $E\cap C \neq \emptyset$ and $E \cap \tau_1(C) \neq\emptyset$, there is some element of $R_1 \setminus S_1$ that fixes $E$; call this element $\tau$.

Define the permutation $\gamma$ by $\gamma^C=g$, and for $y \in C'=\tau_1(C)$, $\gamma(y)=\tau g\tau^{-1}(y)$. We claim that $\gamma \in G_0^{(5/2)}$. Since the blocks of $\mathcal B_\ell$ are orbits of the normal subgroup $\langle \rho_1^{n/\ell}\rangle$ of $R_1$, and those in $C$ are fixed by $g$ and therefore by $\gamma$, those in $C'$ are also fixed by $\gamma$. We must also show that for each $F$ in the $\mathcal B_\ell$-fixer system of $G_0$, there is some element $\beta$ of $G_0$ such that $\gamma\vert_F=\beta\vert_F$. Calculations show that taking $\beta$ to be $\rho_2^{-jn/r}\rho_1^{jj_Fn/r}$ achieves this. Therefore $\gamma \in G_0^{(5/2)}$, as claimed.

Take $G_1=\langle R_1, \gamma^{-1}R_2'\gamma\rangle$. Then from our conclusions using Theorem~\ref{cyclic done} above, $\langle S_1, \gamma^{-1}h^{-1}S_2h\gamma\rangle^C$ admits blocks that $\langle S_1, h^{-1}S_2h\rangle^C$ did not. We can repeat this process; since at each stage new blocks are admitted (in the action on either $C$ or $C'$) and all of the old blocks still exist by Theorem~\ref{same blocks}, the process must terminate, and it can only terminate when $(\delta^{-1}S_2\delta)^C=S_1^C$ for each $C \in \mathcal B_n$.

Let $G_2=\langle R_1, \delta^{-1}R_2'\delta\rangle$, $S_1 =\langle \rho_1\rangle$ and $S_2=\langle \rho_2\rangle$. Since $(\delta^{-1}S_2 \delta)^C=S_1^C$ for each $C \in \mathcal B_n$, we may choose $\rho_2$ so that $\rho_2^C=\rho_1^C$, and $\rho_2^{C'}=(\rho_1^i)^{C'}$, where $\mathcal B_n=\{C,C'\}$, where $i$ is coprime to $n$. If $i=1$ then we are done. Observe that for every $a \mid n$, the orbits of the subgroup $\langle \rho_1^a\rangle$ are the same as the orbits of $\langle \rho_2^a\rangle$. This is obvious on $C$; on $C'$, it follows because $\gcd(i,n)=1$ implies $\langle \rho_1^{ia}\rangle=\langle \rho_1^a\rangle$. Thus the orbits of every subgroup of $S_1$ are blocks of $G_2$ (these subgroups are all normal in $R_1$ and in $\delta^{-1}R_2'\delta$).

Now $\rho_1^{-1}\rho_2$ fixes every point of $C$ and acts as $\rho_1^{i-1}$ on $C'$. Let $k$ be the order of $\rho_1^{i-1}$. Then $\rho_1^{-1}\rho_2 \in \WStab_{G_2}(B)$ for every $B \subset C$ such that $B \in \mathcal B_{k}$  as $\rho_2^C$ and $\rho_1^C$ are cyclic. This implies that the fixer blocks for this block system refine $\mathcal B_n$. Therefore, if we can find a permutation $\delta_1$ that fixes each block of $\mathcal B_k$ setwise and acts as some element of $G_2$ on each of $C$ and $C'$, then $\delta_1$ will be in $G_2^{(5/2)}$. Choose some $x \in C$. We define $\delta_1=\tau_1\tau_3^{-1}\vert_{C'}$ where $\tau_3$ is the element of $\delta^{-1}R_2'\delta$ such that $\tau_3(x)=\tau_1(x)=y \in C'$.

Since $\delta_1$ fixes every point of $C$, it certainly fixes every block of $\mathcal B_k$ in $C$. Choose an arbitrary $z \in C'$. Then $\delta_1(z)=\tau_1\tau_3^{-1}(z)$. We have $z=\rho_1^{is}(y)$ for some $s$, so $\tau_1\tau_3^{-1}(z)=\tau_1\tau_3^{-1}\rho_1^{is}(y)$. We are now using the fact that since $S_1$ is cyclic of index $2$ in $R_1$, every element of $R_1\setminus S_1$ (in particular $\tau_1$) either centralises or inverts each element of $S_1$. Observe that this choice (centralising or inverting) does not depend on the choice of $\tau_1$, since any other element of $R_1 \setminus S_1$ has the form $\tau_1\rho_1^j$. Since $\delta^{-1}R_2'\delta \cong R_1$, if $\tau_1$ centralises the subgroup of order $k$ in $S_1$ then $\tau_3$ must also, and if $\tau_1$ inverts this subgroup, then $\tau_3$ must also. Therefore on any point of $C'$ we have $$\tau_1\tau_3^{-1}\rho_1^{is}=\tau_1\tau_3^{-1}\rho_2^{s}=\tau_1\rho_2^{\pm s}\tau_3^{-1}=\tau_1\rho_1^{\pm s}\tau_3^{-1}=\rho_1^{s}\tau_1\tau_3^{-1}.$$
In particular, $$\tau_1\tau_3^{-1}(z)=\tau_1\tau_3^{-1}\rho_1^{is}(y)=\rho_1^s\tau_1\tau_3^{-1}(y)=\rho_1^s(y)=\rho_1^{(1-i)s}(z)$$
which is in the same block of $\mathcal B_k$ as $z$. Therefore $\delta_1 \in G_2^{(5/2)}$.

Now with the same observations we used in the previous paragraph, we see that for any $z \in C'$, $$\delta_1\rho_1\delta_1^{-1}(z)=\tau_1\tau_3^{-1}\rho_2\tau_3\tau_1^{-1}(z)=\tau_1\rho_2^{\pm 1}\tau_1^{-1}(z)=\tau_1\rho_1^{\pm 1}\tau_1^{-1}(z)=\rho_1(z).$$ Since $\delta_1$ fixes every point of $C$, we also have $(\delta^{-1}\rho_2\delta)^C=\rho_2^C=\rho_1^C$. Thus $\delta_1\delta^{-1}S_2\delta\delta_1^{-1}=S_1$, completing the proof.
\end{proof}

To complete the conjugation and the proof of our main result, we use the following lemma, which says essentially that in the groups $H=\langle R_1, R_2\rangle$ that interest us, knowing that the semiregular index-2 subgroups $S_1<R_1$ and $S_2<R_2$ are conjugate does most of the work to imply that $R_1$ and $R_2$ are conjugate.
This result is not always true when $R_1$ has elements of order $8$. It fails when $R_1 \cong C_k \rtimes C_8$ where $k$ is odd; these groups are not DCI groups (see~\cite{DobsonMS2025}), and what goes wrong in that situation is exactly that two regular subgroups share the same index-2 cyclic group but are not conjugate in the group they generate.

\begin{lem}\label{dihedral unique}
Suppose $R_1\cong R_2$ are regular permutation groups of degree $2n$ with semiregular index-2 cyclic subgroups $S_1$ and $S_2$. (As usual, we assume that $n$ is almost square-free.) Assume also that 
$R_1$ has no elements of order $8$, and that 
if $4 \mid n$ then there is an element of $R_1\setminus S_1$ that inverts the element of order $4$ in $S_1$. 

If $S_1=S_2$ then there is some $\delta \in \langle R_1,R_2\rangle$ such that $R_1=\delta^{-1}R_2\delta$.
\end{lem}

\begin{proof}
Let $\tau_1 \in R_1\setminus S_1$. Since $S_1\triangleleft R_1$, we must have $\tau_1 \in S_1 \rtimes \Aut(S_1)$ and since $S_1$ has index $2$ in $R_1$, $\tau_1^2 \in S_1$, and by choosing $\tau_1$ to lie in a Sylow $2$-subgroup of $R_1$, we may assume that the order of $\tau_1$ is a power of $2$. Therefore for each element of $S_1$, $\tau_1$ either commutes with it or inverts it. Since $R_1\cong R_2$, we can choose $\tau_2 \in R_2\setminus S_2$ such that $\tau_1$ and $\tau_2$ fall into the same category (commuting or inverting) any given element of $S_1=S_2$, and $\tau_1$ and $\tau_2$ have the same order. In fact, we can write $S_1=S_2=\langle \rho,\sigma\rangle$ where $\gcd(|\sigma|,|\rho|)=1$ and for $i =1,2$ we have $\tau_i^{-1}\rho\tau_i=\rho$ and $\tau_i^{-1}\sigma\tau_i=\sigma^{-1}$.

Note that for any $i$ we have $(\tau_2\sigma^i)^2=\tau_2^2$ and therefore $\tau_2\sigma^i$ has the same order as $\tau_2$. Furthermore, $\tau_2\sigma^i$ commutes with $\rho$ and inverts $\sigma$, so we can replace $\tau_2$ by $\tau_2\sigma^i$ for any $i$. If $|\rho|=k_1$ is even then by hypothesis, $4 \nmid k_1$ and a similar argument implies that we can replace $\tau_2$ by $\tau_2\rho^{k_1/2}$.

Suppose that for some arbitrary $x$ in the underlying set $\Omega$, there exist $i, j$ such that $\tau_2(x)=\rho^i\sigma^j\tau_1(x)$. After replacing $\tau_2$ by either $\sigma^{-j}\tau_2$ or possibly $\rho^{k_1/2}\sigma^{-j}\tau_2$ if $k_1 \equiv 2 \pmod{4}$, we may assume that $\tau_2(x)=\rho^i\tau_1(x)$ and if $k_1$ is even then so is $i$.

We have $\tau_1^2, \tau_2^2 \in S_1$ and the order of these elements is a power of $2$. Since $R_1$ has no elements of order $8$, the order of $\tau_1^2$ must be $1$ or $2$. Since $S_1$ has unique elements of orders $1$ and $2$, we must have $\tau_1^2=\tau_2^2$.

Suppose that $y=\rho^a\sigma^b(x)$ for some $a,b$. Then $$\tau_2(y)=\rho^a\sigma^{-b}\tau_2\sigma^{-b}\rho^{-a}(y)=\rho^a\sigma^{-b}\tau_2(x)=\rho^{a+i}\sigma^{-b}\tau_1(x)=\rho^{i}\tau_1\rho^{a}\sigma^b(x)=\rho^i\tau_1(y).$$

Suppose now that $w=\tau_2(y)=\rho^i\tau_1(y)$. Since $\tau_1^2=\tau_2^2$, we have $\tau_2(w)=\tau_2^2(y)=\tau_1^2(y)=\tau_1(\rho^{-i}\tau_2(y))=\tau_1\rho^{-i}(w)=\rho^{-i}\tau_1(w)$. 

If $k_1$ is odd then take $\ell=(k_1+1)/2$; if $k_1$ is $2 \pmod{4}$ then $k_1/2$ is odd and take $\ell=(k_1/2+1)/2$. Recalling that in the latter case $i$ is even, we see that in either case, $2\ell i \equiv i \pmod{k_1}$.

Let $\delta=(\rho^{i}\tau_2^{-1}\tau_1)^\ell$. By the calculations we have just performed, taking $w=\tau_2(y)$ and using the centrality of $\rho$, for any vertex $y$ in the $S_1$-orbit of $x$, we have 
\begin{align*}
\delta^{-1}\tau_2\delta(y)&=(\tau_1^{-1}\tau_2)^\ell\tau_2(\tau_2^{-1}\tau_1)^\ell(y)=
(\tau_1^{-1}\tau_2)^\ell\tau_2\rho^{-i\ell}(y)=\rho^{-i\ell}(\tau_1^{-1}\tau_2)^\ell(w)\\&=\rho^{-2i\ell}\tau_2(y)=\rho^{-2\ell i+i}\tau_1(y)=\tau_1(y).
\end{align*}

For any $w$ in the other $S_1$-orbit, and taking $z=\tau_2(w)$,
\begin{align*}
\delta^{-1}\tau_2\delta(w)&=(\tau_1^{-1}\tau_2)^\ell\tau_2(\tau_2^{-1}\tau_1)^\ell(w)=(\tau_1^{-1}\tau_2)^\ell\tau_2\rho^{i\ell}(w)=\rho^{i\ell}(\tau_1^{-1}\tau_2)^\ell(z)\\&=\rho^{2i\ell}\tau_2(w)=\rho^{2\ell i-i}\tau_1(w)=\tau_1(w).\end{align*}

Observe that since $\rho$ is central and $\sigma$ is inverted by both $\tau_1$ and $\tau_2$, both are centralized by $\delta$. Thus $\delta^{-1}R_2\delta=R_1$, as desired.
\end{proof}

We are at last ready to combine these ideas into a list of groups that are DCI-groups, and in fact that they have this property with respect to the 5/2-closure.

\begin{thrm}\label{main}
Let $n \in \{k,2k\}$ where $k$ is square-free (but may be even). Let $R_1 \cong R_2$ be permutation groups of degree $2n$ acting regularly, that have the following properties:
\begin{itemize}
\item semiregular cyclic subgroups of index $2$, 
\item no elements of order $8$, and
\item if $4 \mid n$ then there is an element of $R_1\setminus S_1$ that inverts the element of order $4$ in $S_1$.
\end{itemize}
Let $H=\langle R_1, R_2\rangle$, and suppose that $H$ has a normal $(\Omega(n)+1)$-step imprimitivity sequence, ending with a block system with two blocks of size $n$. Then there is some $\delta \in H^{(5/2)}$ such that $\delta^{-1}R_2\delta=R_1$. 

In particular, the following families of groups are DCI-groups, are CI-groups for configurations and incidence geometries, and furthermore are DCI-groups with respect to the $5/2$-closure. 
\begin{enumerate}
\item $C_k$ and $C_{2k}$ where $k$ is even (this was previously shown in~\cite{Muzychuk1995,Muzychuk1997} for $2$-closed groups, and \cite{KoikeKMM2019} for balanced configurations);
\item $C_k \times C_2$, where $6 \nmid k$ (this was previously shown in~\cite{KovacsMPRS2023} for digraphs);
\item $D_{k_1} \times C_{k_2}$ where $k_1$ is the order of the dihedral group and $k_1k_2=k$ (this was recently proved in the case $k_2=1$ in~\cite{Kovacs2025dihedral}; 
\item $D_{k_1} \times C_{2k_2}$ where $k_1$ is the order of the dihedral group, $k_1k_2=k$, and $3 \nmid k$;
\item $\textrm{Dic}(k_1) \times C_{k_2}$ where $k_1$ is even, $k_1k_2=k$, and $3 \nmid k$;\label{divby8}
\item $\textrm{Dic}(k_1)\times C_{k_2}$ where $k_1k_2=k$ is odd, and $3 \nmid k_1$;
\end{enumerate}
\end{thrm}

\begin{proof}
The first paragraph is an immediate consequence of combining Theorem~\ref{2 blocks done-ish} with Lemma~\ref{dihedral unique}.

For the second paragraph, all of these families of groups have semiregular cyclic subgroups of index $2$, and no elements of order $8$. The only family of groups whose orders are divisible by $8$ is~\eqref{divby8}, and the element of order $4$ in the index-2 cyclic subgroup is inverted by every element of $R_1\setminus S_1$. By Theorem~\ref{dihedral m-step}, we may assume (after conjugation of $R_2$ within $\langle R_1,R_2\rangle$ if necessary) that for each of these families we can reach a group $\langle R_1, R_2\rangle$ that has a normal $(\Omega(n)+1)$-step imprimitivity sequence, ending with a block system with two blocks of size $n$.  
The result follows from Babai's criterion for the DCI property, together with the definition of being DCI with respect to the $5/2$-closure.
\end{proof}

\providecommand{\bysame}{\leavevmode\hbox to3em{\hrulefill}\thinspace}
\providecommand{\MR}{\relax\ifhmode\unskip\space\fi MR }
\providecommand{\MRhref}[2]{%
  \href{http://www.ams.org/mathscinet-getitem?mr=#1}{#2}
}
\providecommand{\href}[2]{#2}


\end{document}